\documentclass[11pt,a4paper,reqno]{amsart}
\usepackage[margin=27mm,top=27mm,bottom=25mm,headheight=15pt]{geometry}
\usepackage{amsmath,amssymb,amsthm,xcolor}
\usepackage[protrusion=true,expansion=false]{microtype}
\usepackage{enumitem}
\definecolor{navy}{RGB}{20,56,89}
\definecolor{teal}{RGB}{0,83,83}
\usepackage[colorlinks=true,linkcolor=navy,citecolor=teal,urlcolor=teal,
 bookmarksnumbered=true,pdfauthor={Gabriel Fernandes},
 pdftitle={Singular Jonsson cardinals from an extendible cardinal}]{hyperref}
\setlist[enumerate,1]{label=\textup{(\roman*)},ref=\textup{(\roman*)},leftmargin=2.2em,itemsep=3pt,topsep=4pt}
\allowdisplaybreaks[1]
\newtheorem{thm}{Theorem}[section]

\newtheorem{lem}[thm]{Lemma}
\newtheorem{prop}[thm]{Proposition}
\theoremstyle{definition}
\newtheorem{defn}[thm]{Definition}
\newtheorem*{terms}{Definition}
\theoremstyle{remark}

\numberwithin{equation}{section}
\newcommand{\PP}{\mathbb P}
\newcommand{\QQ}{\mathbb Q}
\newcommand{\SSS}{\mathbb S}
\newcommand{\LL}{\mathcal L}
\newcommand{\HH}{\mathcal H}
\newcommand{\FF}{\mathcal F}
\newcommand{\im}{\mathbin{''}}
\newcommand{\res}{\restriction}
\newcommand{\crit}{\operatorname{crit}}

\newcommand{\cf}{\operatorname{cf}}
\newcommand{\rk}{\operatorname{rank}}
\newcommand{\fin}[1]{[#1]^{<\omega}}
\newcommand{\C}{\operatorname{Col}}
\newcommand{\tr}{\rightsquigarrow}
\newcommand{\J}{J\'onsson}
\newcommand{\hyp}{\mathsf E}
\newcommand{\ZFC}{\mathsf{ZFC}}
\newcommand{\GCH}{\mathsf{GCH}}

\newcommand{\pow}{\mathcal P}
\newcommand{\UB}{\operatorname{UB}}

\title[Singular J\'onsson cardinals]{Singular J\'onsson cardinals from an extendible cardinal}
\author[G. Fernandes]{Gabriel Fernandes}
\address{Instituto de Ci\^encias Matem\'aticas e de Computa\c{c}\~ao,
Universidade de S\~ao Paulo, S\~ao Carlos, SP, Brazil}
\email{fernandes@icmc.usp.br}
\date{December 26, 2026}

\begin{document}
\begin{abstract}
Relative to an extendible cardinal, it is consistent with $\ZFC+\GCH$
that the infinite \J{} cardinals are exactly the singular cardinals.
In the same model, both $\aleph_\omega$ and the least fixed point of
the aleph function are Rowbottom.
\end{abstract}
\maketitle

\section{Introduction}

An infinite cardinal $\eta$ is \J{} if every algebra of cardinality
$\eta$ in a countable language has a proper subalgebra of cardinality
$\eta$. The definition comes from a question Bjarni J\'onsson posed
in 1962 about algebras with finitely many finitary operations
\cite[pp.~92--93]{kanamori}. Erd\H{o}s and Hajnal showed that no
$\aleph_n$ with $n<\omega$ is \J{}
\cite[Theorem~2]{erdos-hajnal-jonsson}. This left $\aleph_\omega$ as
the first possible \J{} cardinal. The question at $\aleph_\omega$
already appears in an equivalent form in their 1968 paper on set
mappings \cite[p.~345]{erdos-hajnal-set-mappings}.

Assuming that $\ZFC$ with an extendible cardinal is consistent, we
obtain a model of $\ZFC+\GCH$ in which the infinite \J{} cardinals
are exactly the singular cardinals (Theorem~\ref{classmain}). In this
model, $\aleph_\omega$ and the least fixed point of the aleph function
are both Rowbottom. The construction uses elementary embeddings to
obtain local partition relations, which a selection lemma combines at
singular limits of arbitrary cofinality.

For a set $X$ and a cardinal $\eta$, write $[X]^\eta$
for the subsets of $X$ of size $\eta$ and $[X]^{<\eta}$
for those of size less than $\eta$. Write $\fin X$ for
the finite subsets of $X$, including $\varnothing$, and
$f\im A$ for the image of $A$ under $f$.

\begin{terms}
An infinite cardinal $\eta$ is \emph{\J{}} if for every
$f:\fin \eta\to \eta$ there is $Y\in[\eta]^\eta$ with $f\im\fin Y\ne \eta$.
For an infinite cardinal $\nu<\eta$ write $\UB(\eta,\nu)$ if
\[
 (\forall \xi<\eta)(\forall c:\fin \eta\longrightarrow\xi)
 (\exists Y\in[\eta]^\eta)\quad |c\im\fin Y|\le\nu.
\]
We call $\nu$ a \emph{uniform bound} for $\eta$. An uncountable
cardinal $\eta$ is \emph{Rowbottom} if $\UB(\eta,\aleph_0)$ holds.
\end{terms}

In the set-mapping formulation of Erd\H{o}s and Hajnal at
$\eta=\aleph_\omega$, one requires $f(s)\notin s$ for every $s\in\fin \eta$
and asks for $Y\in[\eta]^\eta$ with $|\eta\setminus f\im\fin Y|=\eta$.
If $\eta$ is \J{}, fix a bijection $b:\eta\times\eta\to\eta$, using
$|\eta\times\eta|=\eta\cdot\eta=\eta$. Define $q:\eta\to\eta$ by
$q(b(\xi,\zeta))=\xi$. Apply the \J{} property
to $q\circ f$ and choose $\xi\in\eta\setminus(q\circ f)\im\fin Y$ for the
resulting $Y\in[\eta]^\eta$. Then
\[
 q^{-1}(\{\xi\})=b\im(\{\xi\}\times\eta)\subseteq\eta\setminus f\im\fin Y,
 \qquad \eta=|q^{-1}(\{\xi\})|\le|\eta\setminus f\im\fin Y|\le\eta.
\]
Conversely, suppose $g:\fin \eta\to \eta$ takes every value on $\fin Y$ for
each $Y\in[\eta]^\eta$. Define $\tilde g$ by $\tilde g(s)=g(s)$
when $g(s)\notin s$ and $\tilde g(s)=\min(\eta\setminus s)$ otherwise.
For $Y\in[\eta]^\eta$ and $\xi<\eta$, we have $|Y\setminus\{\xi\}|=\eta$,
so there is $s\in\fin{Y\setminus\{\xi\}}$ with $g(s)=\xi$. Then
\[
 \xi\notin s,\qquad \xi=g(s)=\tilde g(s)\in\tilde g\im\fin Y.
\]
Thus $\tilde g\im\fin Y=\eta$.

If $\nu^+<\eta$, then $\UB(\eta,\nu)$ implies that $\eta$ is \J{}.
In particular, every uniform bound at a limit cardinal suffices for
the \J{} property. Given $f:\fin\eta\to\eta$, define $c:\fin\eta\to\nu^+$
by
\[
 c(s)=
 \begin{cases}
 f(s),& f(s)<\nu^+,\\
 0,& f(s)\ge\nu^+.
 \end{cases}
\]
By $\UB(\eta,\nu)$ there is $Y\in[\eta]^\eta$ such that
\[
 |\{0\}\cup c\im\fin Y|\le 1+\nu=\nu<\nu^+.
\]
Since $(f\im\fin Y)\cap\nu^+\subseteq c\im\fin Y$, we have
\[
 \varnothing\ne\nu^+\setminus(\{0\}\cup c\im\fin Y)
 \subseteq \eta\setminus f\im\fin Y.
\]

If $\eta$ is singular and $\varepsilon=\cf(\eta)$, fix an increasing
cofinal sequence $\langle\eta_i:i<\varepsilon\rangle$ in $\eta$. Define
$c:\fin\eta\to\varepsilon$ by $c(\{\alpha\})=\min\{i:\alpha<\eta_i\}$
and $c(s)=0$ for all other $s$. For any $Y\in[\eta]^\eta$ and any
$i<\varepsilon$, the inequality $|Y\cap\eta_i|\le|\eta_i|<|Y|$
gives $\alpha\in Y$ with $\eta_i\le\alpha$. It follows that
\[
 i<c(\{\alpha\})<\varepsilon,\qquad
 \sup\{c(\{\alpha\}):\alpha\in Y\}=\varepsilon .
\]
If $Y$ witnesses $\UB(\eta,\nu)$ for $c$, then
\[
 \varepsilon=\cf(\varepsilon)
 \le|\{c(\{\alpha\}):\alpha\in Y\}|
 \le|c\im\fin Y|
 \le\nu.
\]
In particular, if $\eta$ is singular and Rowbottom, then
$\cf(\eta)=\omega$.

At $\aleph_\omega$, Eskew \cite{eskew} studies a strengthening of the
\J{} property, and Apter and Koepke \cite{ak} analyze the consistency
strength of the Rowbottom property without choice. For singular
\J{} cardinals of uncountable cofinality, Tryba \cite{tryba} proved
that the smaller \J{} cardinals contain a closed unbounded set.
Shelah \cite{ms} gives a sufficient condition for the \J{} property
at a singular cardinal in terms of mutual stationarity.

Let $F$ enumerate the fixed points of the aleph function in
increasing order, with $F(0)$ the least such fixed point. Thus $\aleph_{F(\xi)}=F(\xi)$
for every ordinal $\xi$.

Throughout, inaccessible means strongly inaccessible. We write
$\crit(v)$ for the critical point of an elementary embedding $v$.
A cardinal $\kappa$ is \emph{extendible} if for every ordinal $\rho>\kappa$
there is an elementary embedding $v:V_\rho\to V_\sigma$ for some
ordinal $\sigma$, with $\crit(v)=\kappa$ and $v(\kappa)>\rho$. The set forcing construction uses the following local form
of extendibility.
\begin{defn}
For an inaccessible $\Omega$ and an uncountable cardinal $\kappa<\Omega$,
let $\hyp^*(\kappa,\Omega)$ mean that for every $\kappa<\xi<\Omega$ there are
inaccessible cardinals $\rho,\sigma<\Omega$ and an elementary embedding
\begin{equation}\label{height}
 v:V_\rho\longrightarrow V_\sigma,\qquad
 \crit(v)=\kappa,\qquad \xi<\rho<v(\kappa).
\end{equation}
\end{defn}

\begin{thm}[Set forcing]\label{main}
Let $\Omega$ be inaccessible and suppose that $\hyp^*(\kappa,\Omega)$
holds for an uncountable cardinal $\kappa<\Omega$. There is a set
forcing extension $W$ in which $\Omega$ remains inaccessible and
$V_\Omega^W$ satisfies $\ZFC+\GCH$. In $V_\Omega^W$ every singular
cardinal is \J{}, and both $\aleph_\omega$ and $F(0)$ are Rowbottom.
If $\chi$ is the least inaccessible cardinal of $W$, then
$V_\chi^W$ is a transitive model of $\ZFC+\GCH$ in which the
infinite \J{} cardinals are exactly the singular cardinals and
both $\aleph_\omega$ and $F(0)$ are Rowbottom.
\end{thm}

\begin{thm}[Relative consistency]\label{classmain}
If $\ZFC$ with an extendible cardinal is consistent, so is
$\ZFC+\GCH$ together with the following two statements.
\begin{enumerate}
\item An infinite cardinal is \J{} if and only if it is singular.
\item Both $\aleph_\omega$ and $F(0)$ are Rowbottom.
\end{enumerate}
\end{thm}

The local hypothesis in Theorem~\ref{main} is equivalent to
extendibility inside $V_\Omega$.

\begin{prop}\label{large}
Let $\Omega$ be inaccessible and let $\kappa<\Omega$ be an uncountable
cardinal. Then $\hyp^*(\kappa,\Omega)$ holds if and only if $V_\Omega$
regards $\kappa$ as extendible. In particular, it holds if $\kappa<\Omega$
are both extendible. It also holds with $\Omega=v(\kappa)$ if
$v:V_\rho\to V_\sigma$ is an elementary embedding, $\rho$ and $\sigma$
are inaccessible cardinals, $\crit(v)=\kappa$, and $v(\kappa)<\rho$.
\end{prop}
\begin{proof}
Suppose $\hyp^*(\kappa,\Omega)$ holds and fix $\kappa<\xi<\Omega$.
Take a witness $v:V_\rho\to V_\sigma$ to \eqref{height} at $\xi$.
Elementarity gives an elementary restriction
$v\res V_\xi:V_\xi\to V_{v(\xi)}$ with
\[
 \crit(v\res V_\xi)=\kappa,\qquad
 \xi<\rho<v(\kappa)<v(\xi)<\sigma<\Omega .
\]
The graph has rank at most $v(\xi)+3<\Omega$, so the restriction
witnesses extendibility at $\xi$ in $V_\Omega$.

Conversely, work in $V_\Omega$. For an extendibility embedding
$v:V_\rho\to V_\sigma$ with $\kappa+\omega<\rho$, define
$U=\{A\subseteq\kappa:\kappa\in v(A)\}$. Elementarity gives
$v(\kappa\setminus A)=v(\kappa)\setminus v(A)$ and
$v(\{\alpha\})=\{\alpha\}$ for $\alpha<\kappa$, so $U$ is a
nonprincipal ultrafilter. For a sequence
$\langle A_\alpha:\alpha<\zeta\rangle$ in $U$ with $\zeta<\kappa$,
$v(\zeta)=\zeta$ and
\[
 \kappa\in\bigcap_{\alpha<\zeta}v(A_\alpha)
 =v\left(\bigcap_{\alpha<\zeta}A_\alpha\right).
\]
Thus $U$ is $\kappa$-complete. Since
$\rk(U)\le\kappa+1<\rho$, the source sees that $\kappa$
is measurable. The target sees that $v(\kappa)$ is measurable,
and $v(\kappa)+\omega=v(\kappa+\omega)<\sigma$ ensures that the
target contains all subsets of $v(\kappa)$ and the sequences
needed for this assertion. For every $\xi<\Omega$ we can take
$\max\{\xi,\kappa+\omega\}<\rho<\Omega$, so
$\xi<\rho<v(\kappa)<\Omega$. Hence the inaccessible cardinals
are unbounded in $\Omega$.

Given $\kappa<\xi<\Omega$, take an inaccessible $\rho$ with
$\xi<\rho<\Omega$. Take an extendibility embedding
$v:V_{\rho+\omega}\to V_\sigma$ and restrict it to $V_\rho$.
The target regards $v(\rho)$ as inaccessible. Since
$\sup_{n<\omega}v(\rho+n)=v(\rho)+\omega\le\sigma$, inaccessibility
of $v(\rho)$ is computed correctly there. The restriction
$v\res V_\rho:V_\rho\to V_{v(\rho)}$ therefore has the parameters
\[
 \crit(v\res V_\rho)=\kappa,\qquad
 \xi<\rho<\rho+\omega<v(\kappa)<v(\rho)<\Omega,
\]
as required in \eqref{height}.

For two extendibles $\kappa<\Omega$ and any $\xi\in(\kappa,\Omega)$,
fix a witness $u:V_\xi\to V_\upsilon$ to extendibility of $\kappa$
at $\xi$. Choose an extendibility embedding $w$ with critical
point $\Omega$ and source height $\beta$ satisfying
\[
 \max\{\Omega+\omega,\upsilon+\omega,\rk(u)\}<\beta<w(\Omega).
\]
Then $u\in V_{w(\Omega)}$. Since $w\res V_\Omega$ is the identity and
$V_\Omega\prec V_{w(\Omega)}$, the existence of a witness with
parameters $\kappa,\xi$ reflects to $V_\Omega$.

For the last assertion put $\theta_v=v(\kappa)$. The measure derived from
$v$ makes $\kappa$ measurable, and elementarity makes $\theta_v$ inaccessible.
Since $v$ fixes $V_\kappa$ pointwise, restriction gives $V_\kappa\prec V_{\theta_v}$.
The hypothesis $\theta_v<\rho$ ensures that $V_\rho$ contains the two
structures and their satisfaction relations. Applying $v$ to
this assertion gives $V_{\theta_v}\prec V_{v(\theta_v)}$. For
$\kappa<\xi<\theta_v$,
\[
 \xi<v(\kappa)=\theta_v<v(\xi)<v(\theta_v),\qquad
 \rk(v\res V_\xi)\le v(\xi)+3<v(\theta_v).
\]
The last inequality uses the inaccessibility of $v(\theta_v)$
by elementarity. Thus $v\res V_\xi:V_\xi\to V_{v(\xi)}$
witnesses extendibility at $\xi$ in $V_{v(\theta_v)}$.
The existence of such a map, with parameters $\kappa,\xi$, reflects to $V_{\theta_v}$.
\end{proof}

Section~\ref{sel} proves a selection lemma. It turns bounds on the
colors within individual intervals into a bound at a singular limit.
The main point is to control finite sets that meet more than one
interval.

Section~\ref{preparation} gives the preparation for the set iteration.
Suppose $\QQ$ is the iteration constructed so far and $\Gamma$ lists
the cardinals in $[\kappa,\lambda]$ after forcing with $\QQ$.
The preparation supplies an embedding $j$ for which $\QQ$ is an
initial segment of $j(\QQ)$. Section~\ref{step} describes the next
two forcing steps, which we call a \emph{block}. First we force with
the quotient of $j(\QQ)$ by the given $\QQ$-generic. Then we use a
L\'evy collapse to make $j(\kappa)$ the successor of $\lambda$.
The list is now $\Gamma{}^\frown j(\Gamma)$.

Section~\ref{transfersec} uses the first lift to obtain the local
partition relation with the fixed bound $\mu=(\kappa^+)^V$.
Section~\ref{liftsec} uses the second lift to obtain the families
needed by the selection lemma. Both lifts adapt the block arguments
of \cite{base}. The conclusions persist through the closed tails.

Section~\ref{limits} treats limit stages and the final collapse.
At a singular limit $\Lambda$, the selection lemma gives the bound
$\max\{\mu,\cf(\Lambda)\}$. After the final collapse of $\mu$ to
$\omega$, the suprema at stages $\omega$ and $\kappa+\omega$ become
$\aleph_\omega$ and $F(0)$, respectively. Both are Rowbottom.
We also explain how to exclude regular \J{} cardinals.

Section~\ref{classforcing} gives the relative consistency proof from
one extendible cardinal. We run the iteration along the ordinals
of a countable model. Pretameness gives the axioms of $\ZFC$ other
than Power Set. Closure of the tails gives Power Set and lets the
cardinal calculations pass to the union.

\section{Selection at arbitrary cofinality}\label{sel}

We use partition relations on intervals cofinal in a singular
cardinal. For cardinals $\upsilon\le \delta$ write
$(\delta,\theta)\tr(\upsilon,\tau)$ if every $c:\fin \delta\to\theta$ has
a set $Y\in[\delta]^\upsilon$ with $|c\im\fin Y|\le\tau$.

\begin{defn}\label{choices}
Let $\varepsilon<\theta\le\Delta$ be infinite cardinals. Put
$X=[\Delta]^{<\theta}$. Let $R$ be a preorder
with a greatest element and let $\FF:R\to\pow(\pow(X))$.
We say that $(R,\FF)$ satisfies $\mathsf S_\varepsilon(\theta,\Delta)$
if every decreasing sequence in $R$ of length at most $\varepsilon$
has a lower bound and the following hold for every $p\in R$.
\begin{enumerate}
\item If $q\le p$, then $\FF(p)\subseteq\FF(q)$.
For every $\gamma<\Delta$, $\{x\in X:\gamma\in x\}\in\FF(p)$.
\item For every partition of $X$ into fewer than $\theta$ pieces,
there are $q\le p$ and a piece $A$ of the partition with $A\in\FF(q)$.
\item Every subfamily of $\FF(p)$ of size at most $\varepsilon$ has
nonempty intersection.
\end{enumerate}
\end{defn}

\begin{lem}\label{selection}
Let $\Lambda$ be a singular cardinal of cofinality $\varepsilon$ and let
$\tau<\Lambda$ be an infinite cardinal. Suppose that for each $i<\varepsilon$
there are cardinals $\upsilon_i,\delta_i,\theta_i,\Delta_i$ satisfying
the following conditions.
\begin{enumerate}
\item $\tau\le\upsilon_i\le \delta_i<\Lambda$, $\sup_{i<\varepsilon}\upsilon_i=\Lambda$,
$\max\{\varepsilon,\tau\}<\theta_i\le \delta_i$, $\Delta_i=2^{\delta_i}<\Lambda$ and
$\sup_{h<i}2^{\Delta_h}<\theta_i$.
\item $\theta_i$ is regular, $\theta_i^{<\theta_i}=\theta_i$ and
$(\delta_i,\theta_i)\tr(\upsilon_i,\tau)$.
\item There exists a pair $(R_i,\FF_i)$ satisfying
$\mathsf S_\varepsilon(\theta_i,\Delta_i)$.
\end{enumerate}
Then $\UB(\Lambda,\max\{\varepsilon,\tau\})$ holds.
\end{lem}
\begin{proof}
For a fixed finite set of interval indices, the points in the higher
intervals determine a function of the points in the lower intervals.
We choose the sets in the intervals so that, reading those indices in
decreasing order, at most $\tau$ such functions occur at each step.

Put $X_i=[\Delta_i]^{<\theta_i}$. The singletons give $\Delta_i\le |X_i|$.
For the upper bound, each member of $X_i$ can be
enumerated by a $\delta_i$-sequence using one padding symbol,
since $\theta_i\le\delta_i$. Thus
\[
 \Delta_i\le |X_i|\le(\Delta_i+1)^{\delta_i}
 =\Delta_i^{\delta_i}
   =(2^{\delta_i})^{\delta_i}
   =2^{\delta_i\cdot\delta_i}
   =\Delta_i .
\]

\smallskip
\noindent\emph{Simultaneous choices.}
A tuple $\langle x_i:i<\varepsilon\rangle\in\prod_{i<\varepsilon}X_i$ can
satisfy any prescribed family of at most $\varepsilon$ conditions of the form
\begin{equation}\label{membership}
 H((x_j)_{j\in u})\in x_i,\qquad
 u\in[\varepsilon\setminus(i+1)]^{<\omega},\qquad
 H:\prod_{j\in u}X_j\longrightarrow\Delta_i .
\end{equation}
Well-order the conditions in order type at most $\varepsilon$ and start
with the greatest element of each $R_i$. At limit stages we take a
lower bound in every coordinate, including at the end if the
enumeration has limit order type.

To impose one condition with $u\ne\varnothing$, put $j=\max u$,
$u'=u\setminus\{j\}$ and $h=\max(\{i\}\cup u')$. For $a\in X_j$ define
$H_a:\prod_{\ell\in u'}X_\ell\to\Delta_i$ by
$H_a((x_\ell)_{\ell\in u'})=H((x_\ell)_{\ell\in u'},a)$.
Partition $X_j$ by the values of $a\mapsto H_a$. For $\ell<h$,
\[
 \delta_\ell\le 2^{\Delta_\ell}<\theta_h\le\delta_h,\qquad
 \Delta_\ell=2^{\delta_\ell}\le 2^{\delta_h}=\Delta_h.
\]
Thus $\Delta_i\le\Delta_h$ and
\[
 \left|\prod_{\ell\in u'}X_\ell\right|
 \le \Delta_h^{|u'|}\le \Delta_h .
\]
The number of cells is therefore bounded by
\begin{align*}
 \Delta_i^{|\prod_{\ell\in u'}X_\ell|}
 &\le (2^{\Delta_h})^{\Delta_h}\\
 &=2^{\Delta_h\cdot\Delta_h}=2^{\Delta_h}<\theta_j .
\end{align*}
By Definition~\ref{choices}(ii) we may strengthen the condition
at $j$ so that its family contains one cell. Replace $H$ by the
common function on this cell and continue in decreasing order.
The procedure ends with a constant $\gamma<\Delta_i$. If
$u=\varnothing$, $H$ is already constant. In either case the
requirement on $x_i$ is membership in $\{x\in X_i:\gamma\in x\}$,
which already belongs to the family at $i$.

For each $i$, let $\mathcal A_i$ be the family of sets chosen at
coordinate $i$ and $p_i$ the final condition there. Monotonicity
gives $\mathcal A_i\subseteq\FF_i(p_i)$, and
$|\mathcal A_i|\le\varepsilon\cdot\aleph_0=\varepsilon$ since each
requirement contributes only finitely many sets. By
Definition~\ref{choices}(iii), take $x_i\in\bigcap\mathcal A_i$ in
$X_i$. For a given requirement, write
$u=\{j_0>\cdots>j_{m-1}\}$ and let $H^{(k)}$ be the common function
after the first $k$ substitutions, starting with $H^{(0)}=H$.
When $m>0$, each $x_{j_k}$ belongs to the cell chosen for that substitution, so
\[
 H((x_j)_{j\in u})
 =H^{(1)}((x_j)_{j\in u\setminus\{j_0\}})
 =\cdots=H^{(m)}(\varnothing)=\gamma\in x_i .
\]
If $u=\varnothing$, this reduces to $H(\varnothing)=\gamma\in x_i$.

\smallskip
\noindent\emph{Sections of a coloring.}
Fix $c:\fin \Lambda\to\xi$, where $\xi<\Lambda$. Since
$\sup_{i<\varepsilon}\delta_i=\Lambda$, take $i_0<\varepsilon$
with $\xi<\delta_{i_0}$. Then
\[
 \xi<\delta_{i_0}\le 2^{\Delta_{i_0}}<\theta_{i_0+1}.
\]
Reindex the tail from $i_0+1$, which has order type $\varepsilon$,
so that $\xi<\theta_0$. Put
\[
 \delta_i^-=\sup_{h<i}\delta_h,\qquad I_i=[\delta_i^-,\delta_i),\qquad
 \HH_i=\{h:h:\fin{\delta_i}\to\xi\}.
\]
The spacing hypothesis gives
\[
 \delta_i^-=\sup_{h<i}\delta_h
 \le\sup_{h<i}2^{\Delta_h}<\theta_i\le\delta_i .
\]
Since $|\delta_i^-|<\delta_i$, we have
\[
 \delta_i=|\delta_i^-\cup I_i|
 =|\delta_i^-|+|I_i|=\max\{|\delta_i^-|,|I_i|\}=|I_i|.
\]
For every infinite cardinal $\zeta$, singleton inclusion and
enumeration by finite tuples give
\[
 \zeta\le|\fin\zeta|
 \le\aleph_0\cdot\sup_{n<\omega}\zeta^n=\zeta .
\]
Thus
\[
 |\HH_i|=|\xi|^{\delta_i}\le(2^{\delta_i})^{\delta_i}=\Delta_i,
 \qquad
 |[\HH_i]^{\le\tau}|\le(|\HH_i|+1)^\tau\le\Delta_i^\tau
 \le\Delta_i^{\delta_i}=\Delta_i .
\]
Hence there is a surjection $d_i:\Delta_i\to[\HH_i]^{\le\tau}$.
For $x\in X_i$ put $L_i(x)=\bigcup_{\gamma\in x}d_i(\gamma)$, so
\[
 |L_i(x)|\le |x|\cdot\tau\le\max\{|x|,\tau\}<\theta_i.
\]

For each $x$, define the color of $s\in\fin{I_i}$ to be the function
\[
 L_i(x)\times\fin{\delta_i^-}\longrightarrow\xi,\qquad
                         (h,t)\longmapsto h(t\cup s).
\]
The size of the domain satisfies
\[
 |L_i(x)\times\fin{\delta_i^-}|
 \le\max\{\aleph_0,|x|,\tau,|\delta_i^-|\}<\theta_i .
\]
The number of functions is therefore bounded by
\[
 |\xi|^{|L_i(x)|\cdot|\fin{\delta_i^-}|}
 \le\theta_i^{<\theta_i}=\theta_i .
\]
Write $C_x(s)$ for this function. Use $|I_i|=\delta_i$ to apply
$(\delta_i,\theta_i)\tr(\upsilon_i,\tau)$ to $C_x$, obtaining
$Y_i(x)\in[I_i]^{\upsilon_i}$ with $|C_x\im\fin{Y_i(x)}|\le\tau$.
For $h\in L_i(x)$ define $\pi_h(g)$ by $\pi_h(g)(t)=g(h,t)$. Then
\begin{align*}
 \big|\{t\mapsto h(t\cup s):s\in\fin{Y_i(x)}\}\big|
 &=|\pi_h\im(C_x\im\fin{Y_i(x)})|\\
 &\le |C_x\im\fin{Y_i(x)}|\le\tau .
\end{align*}

For $i<\varepsilon$ and finite $u\subseteq\varepsilon\setminus(i+1)$ define,
as a function of $\vec x_u=(x_j)_{j\in u}$,
\[
 \LL_{i,u}(\vec x_u)=
 \left\{t\mapsto c(t\cup s):s\in
 \left[\bigcup_{j\in u}Y_j(x_j)\right]^{<\omega}\right\}
 \subseteq\HH_i,\qquad t\in\fin{\delta_i}.
\]
In \eqref{membership} let $H(\vec x_u)$ be the least $\gamma$
with $d_i(\gamma)=\LL_{i,u}(\vec x_u)$ if this family has size
at most $\tau$. Otherwise let $H(\vec x_u)$ be the least $\gamma$
with $d_i(\gamma)=\varnothing$. The pairs $(i,u)$ form a subset of
$\varepsilon\times[\varepsilon]^{<\omega}$, of size
$\varepsilon\cdot|[\varepsilon]^{<\omega}|=\varepsilon$.
The simultaneous choices give a tuple $\langle x_i:i<\varepsilon\rangle$.
Whenever $|\LL_{i,u}|\le\tau$, the chosen value $\gamma=H(\vec x_u)$
satisfies $\gamma\in x_i$ and $\LL_{i,u}=d_i(\gamma)
\subseteq\bigcup_{\beta\in x_i}d_i(\beta)=L_i(x_i)$. Thus
\begin{equation}\label{sectionbound}
         |\LL_{i,u}|\le\tau\quad\Longrightarrow\quad
                           \LL_{i,u}\subseteq L_i(x_i).
\end{equation}
Here and below $\LL_{i,u}$ is evaluated at the chosen tuple.

\smallskip
\noindent\emph{Counting the colors.}
Write $Y_i=Y_i(x_i)$. Fix a nonempty finite $w\subseteq\varepsilon$
and consider its indices in decreasing order. At the largest $i$,
$\LL_{i,\varnothing}=\{c\res\fin{\delta_i}\}$ and
$|\LL_{i,\varnothing}|=1\le\tau$.
Suppose that at index $i$ the family corresponding to the already
treated indices $u$ has size at most $\tau$. By
\eqref{sectionbound} each of its members belongs to $L_i(x_i)$.
For $f\in\LL_{i,u}$, let $\mathcal G_f$ be the family of functions
$t\mapsto f(t\cup s)$ on $\fin{\delta_i^-}$ for $s\in\fin{Y_i}$.
The bound for $C_{x_i}$ gives $|\mathcal G_f|\le\tau$. With
$\mathcal G=\bigcup_{f\in\LL_{i,u}}\mathcal G_f$, we obtain
\[
 |\mathcal G|\le|\LL_{i,u}|\cdot\sup_{f\in\LL_{i,u}}|\mathcal G_f|
 \le|\LL_{i,u}|\cdot\tau\le\tau\cdot\tau=\tau .
\]
If $h$ is the next index in $w$, then $\delta_h\le\delta_i^-$.
For $s\in[\bigcup_{j\in u\cup\{i\}}Y_j]^{<\omega}$, let
$s_i=s\cap Y_i$ and $s_u=s\cap\bigcup_{j\in u}Y_j$. Then
$s=s_i\cup s_u$, and for $t\in\fin{\delta_h}$ we have
$c(t\cup s)=c((t\cup s_i)\cup s_u)$ with $t\cup s_i\in\fin{\delta_i}$.
Conversely every such pair $(s_i,s_u)$ yields a finite subset
of the new union. Hence
\[
 \LL_{h,u\cup\{i\}}=\{g\res\fin{\delta_h}:g\in\mathcal G\},
 \qquad |\LL_{h,u\cup\{i\}}|\le|\mathcal G|\le\tau .
\]

At the least index of $w$, use the corresponding $\mathcal G$ to get
\begin{align*}
 c\im\left[\bigcup_{i\in w}Y_i\right]^{<\omega}
 &=\{g(\varnothing):g\in\mathcal G\},\\
 \left|c\im\left[\bigcup_{i\in w}Y_i\right]^{<\omega}\right|
 &\le|\mathcal G|\le\tau .
\end{align*}
For $w=\varnothing$, the image is $\{c(\varnothing)\}$ and has
size $1\le\tau$.
For $Y=\bigcup_{i<\varepsilon}Y_i$ we have
\[
 \Lambda=\sup_{i<\varepsilon}|Y_i|\le |Y|\le\Lambda,
 \qquad
 \fin Y=\bigcup_{w\in[\varepsilon]^{<\omega}}
                 \left[\bigcup_{i\in w}Y_i\right]^{<\omega}.
\]
It follows that
\[
 |c\im\fin Y|\le |[\varepsilon]^{<\omega}|\cdot\tau
      =\varepsilon\cdot\tau=\max\{\varepsilon,\tau\}.
\]
\end{proof}
\begin{lem}\label{preserve}
Let $\eta$ be a strong limit cardinal and $\nu<\eta$ an infinite
cardinal. Suppose $\UB(\eta,\nu)$ holds. Every $\nu^+$-cc forcing
preserves $\eta$ and forces $\UB(\eta,|\nu|)$, where $|\nu|$ is
computed in the extension.
\end{lem}
\begin{proof}
Let $\PP$ be $\nu^+$-cc. If $p\in\PP$ forces a surjection
$\dot f:\check\lambda\to\check\chi$ with $\lambda<\chi$ and
$\chi\ge\nu^+$ a ground-model cardinal, put
\[
 B_\alpha=\{\gamma<\chi:(\exists q\le p)\
                 q\Vdash\dot f(\check\alpha)=\check\gamma\}
 \qquad(\alpha<\lambda).
\]
In each coordinate, conditions deciding distinct values are
incompatible, so $|B_\alpha|<\nu^+$ and
\[
 \left|\bigcup_{\alpha<\lambda} B_\alpha\right|
 \le |\lambda|\cdot\nu\le\max\{|\lambda|,\nu\}<\chi .
\]
But $p\Vdash\operatorname{ran}(\dot f)\subseteq
\bigcup_{\alpha<\lambda} B_\alpha$, contradicting surjectivity.
In particular, $\eta$ remains a cardinal.

Given a name for a coloring, strengthen the condition to a $p$
that decides the target ordinal $\xi<\eta$, so that
$p\Vdash\dot c:\fin \eta\to\xi$. For $s\in\fin \eta$ let
\[
 A_s=\{\gamma<\xi:(\exists q\le p)\ q\Vdash\dot c(\check s)=\check\gamma\}.
\]
The same incompatibility argument gives $|A_s|<\nu^+$, hence
$|A_s|\le\nu$. Put $\mathcal A=\{A_s:s\in\fin\eta\}$. As $\eta$ is a
strong limit,
$|\mathcal A|\le|\pow(\xi)|=2^{|\xi|}<\eta$. Fix a bijection
$e:|\mathcal A|\to\mathcal A$ and apply $\UB(\eta,\nu)$ to the
coloring $s\mapsto e^{-1}(A_s)$ to obtain $Y\in[\eta]^\eta$ with
$|\mathcal A_Y|=|\{e^{-1}(A_s):s\in\fin Y\}|\le\nu$, where
$\mathcal A_Y=\{A_s:s\in\fin Y\}$. In the ground model,
\[
 \left|\bigcup\mathcal A_Y\right|\le|\mathcal A_Y|\cdot\nu
 \le\nu\cdot\nu=\nu .
\]
Therefore
\[
 p\Vdash Y\in[\eta]^\eta,\qquad
 p\Vdash \dot c\im\fin Y\subseteq\bigcup\mathcal A_Y,\qquad
 p\Vdash |\dot c\im\fin Y|\le\left|\bigcup\mathcal A_Y\right|\le|\nu|.
\]
\end{proof}

\section{The preparation}\label{preparation}
For the set construction let $\Omega$ be inaccessible and assume
$\hyp^*(\kappa,\Omega)$. The preparation $\PP(\kappa)$ is defined from a
function $g$. For suitable $A$ and $j$, the equality
$j(g)(\kappa)=(A,\beta)$ gives $\PP(\kappa)*A$ as an initial segment of
$j(\PP(\kappa))$ and makes its stages in $(\kappa,\beta]$ trivial.

As in the proof of Proposition~\ref{large}, the measure derived from
a witness $v$ to~\eqref{height} makes $\kappa$ measurable in $V_\rho$.
By elementarity, $v(\kappa)$ is measurable in $V_\sigma$. The rank
$V_\sigma$ contains all subsets of $v(\kappa)$ and all sequences of
these subsets of length less than $v(\kappa)$, so $v(\kappa)$ is
measurable in $V$. Thus~\eqref{height} gives unboundedly many
inaccessible cardinals below $\Omega$.

\begin{lem}\label{anticipate}
Let $\Omega$ be inaccessible and assume $\hyp^*(\kappa,\Omega)$.
There is $g:\kappa\to V_\kappa$ such that for every $x\in V_\Omega$ and
every $d<\Omega$ there is an elementary embedding $j:V_\rho\to V_\sigma$
with $\rho$ and $\sigma$ inaccessible cardinals below $\Omega$ and
\[
 \crit(j)=\kappa,\qquad \max\{\kappa,d,\rk(x)\}<\rho<j(\kappa),\qquad j(g)(\kappa)=x.
\]
\end{lem}
\begin{proof}
We first prove the assertion without the bound $d$. For an inaccessible $\gamma$,
$f:\gamma\to V_\gamma$ and a set $y$, let $\Phi(\gamma,f,y)$
assert that there is an elementary embedding $w:V_{\rho_w}\to V_{\sigma_w}$
such that $\rho_w$ and $\sigma_w$ are inaccessible cardinals in the
ambient structure and
\[
 \crit(w)=\gamma,\qquad
 \max\{\gamma,\rk(y)\}<\rho_w<w(\gamma),\qquad w(f)(\gamma)=y.
\]
This is first order by satisfaction for set structures. A witness
in a full rank of inaccessible height remains a witness in every
larger full rank of limit cardinal height.

For parameters in $V_\kappa$, the structures $V_\kappa$ and $V_\Omega$
agree on $\Phi$. Indeed, a witness in $V_\Omega$ belongs, together
with its domain and target, to some $V_{v(\kappa)}$ by~\eqref{height}.
If the witness is $w:V_{\rho_w}\to V_{\sigma_w}$, the map and
the two satisfaction relations have rank below
$\max\{\rho_w,\sigma_w\}+\omega$. We choose $v$ with
\[
 \max\{\rho_w,\sigma_w\}+\omega<\rho<v(\kappa).
\]
Thus the same map is a witness there.
Since $v$ fixes $V_\kappa$ pointwise and $v(V_\kappa)=V_{v(\kappa)}$,
we have $V_\kappa\prec V_{v(\kappa)}$. This gives the downward implication.

For each $v:V_\rho\to V_\sigma$ as in~\eqref{height}, we conclude that
\[
 V_\rho\models\forall\vec u\in V_\kappa\
       \bigl(\Phi^{V_\kappa}(\vec u)\longleftrightarrow\Phi(\vec u)\bigr).
\]
Applying $v$, we obtain agreement between $V_{v(\kappa)}$ and $V_\sigma$
for every parameter tuple in $V_{v(\kappa)}$.

Fix a well-order of $V_\kappa$. At an inaccessible stage $\gamma<\kappa$
with $g\im\gamma\subseteq V_\gamma$, let $g(\gamma)$ be the first
set of minimum rank among the $y\in V_\kappa$ satisfying
$V_\kappa\models\neg\Phi(\gamma,g\res\gamma,y)$, if such a set exists.
In all other cases let $g(\gamma)=\varnothing$.

Suppose $V_\Omega\models\neg\Phi(\kappa,g,x)$ and let
$\xi=\max\{\kappa,\rk(x)\}$. Choose an inaccessible $\rho_0\in(\xi,\Omega)$
and take $v$ from~\eqref{height} at $\rho_0$. Since
$\max\{\rk(g),\rk(x)\}<\rho_0<\rho<v(\kappa)$, the parameters
belong to $V_{v(\kappa)}$, and $V_{v(\kappa)}\models\neg\Phi(\kappa,g,x)$.
For $\gamma<\kappa$ we have $v(g)(\gamma)=v(g(\gamma))=g(\gamma)$,
so $v(g)\res\kappa=g$. The rule
at $\kappa$ gives $y=v(g)(\kappa)$ with $\rk(y)\le\rk(x)$ and
$V_{v(\kappa)}\models\neg\Phi(\kappa,g,y)$. But the restriction
\[
              v\res V_{\rho_0}:V_{\rho_0}\longrightarrow V_{v(\rho_0)}
\]
has rank $<v(\rho_0)+\omega<\sigma$ and its two heights are
inaccessible. The inequalities and the evaluations are
\[
 \max\{\kappa,\rk(y)\}\le\xi<\rho_0<\rho<v(\kappa),
 \qquad (v\res V_{\rho_0})(g)(\kappa)=v(g)(\kappa)=y.
\]
Hence the restriction witnesses $\Phi(\kappa,g,y)$ in $V_\sigma$,
a contradiction.

Apply the conclusion to the ordered pair $(x,d)$, obtaining a
witness $j:V_\rho\to V_\sigma$. Let $g_0$ take the first coordinate
wherever $g$ takes an ordered-pair value, and $\varnothing$ elsewhere.
With $\pi_0$ denoting first-coordinate projection, elementarity gives
\[
 j(g_0)(\kappa)=\pi_0(j(g)(\kappa))=x,
 \qquad
 \max\{\kappa,d,\rk(x)\}
 \le\max\{\kappa,\rk((x,d))\}<\rho<j(\kappa).
\]
\end{proof}

A subset of a forcing order is directed if every pair of its members
has a common extension in the subset. An order is $<\eta_{\mathrm{cl}}$-directed
closed if each directed subset of size less than $\eta_{\mathrm{cl}}$ has a lower
bound. We use $\eta$-cc to mean that all antichains have size less
than $\eta$.

Each collapse is computed in the extension by the preceding
coordinates, since earlier forcing can add conditions to the
collapse. An expression specifies the ordinal parameters and the
formula defining each factor in its intermediate extension.

\begin{defn}\label{collapse}
For regular $\eta_0<\eta_1$, with $\eta_0$ infinite, let $\C(\eta_0,\eta_1)$ be the
partial functions of size $<\eta_0$ on
$\{(\alpha,i):2\le\alpha<\eta_1,\ i<\eta_0\}$ with value below $\alpha$
at $(\alpha,i)$, ordered by reverse inclusion. The same formula
defines an order for all infinite ordinal parameters $\eta_0<\eta_1$, with
the size bound interpreted as $|\operatorname{dom}(p)|<\eta_0$.
\end{defn}

When $\eta_0$ and $\eta_1$ are regular cardinals, this order is
$<\eta_0$-directed closed and collapses each ordinal in $[\eta_0,\eta_1)$ to size
$\eta_0$. For a directed family $\mathcal D$ with $|\mathcal D|<\eta_0$,
the union $p=\bigcup\mathcal D$ is a function, and regularity gives
\[
 |\operatorname{dom}(p)|
 =\left|\bigcup_{q\in\mathcal D}\operatorname{dom}(q)\right|
 \le |\mathcal D|\cdot\sup_{q\in\mathcal D}|\operatorname{dom}(q)|
 <\eta_0 .
\]
For $\eta_0\le\alpha<\eta_1$ and $i<\eta_0$, the conditions with
$(\alpha,i)\in\operatorname{dom}(p)$ form a dense set. Also,
\[
 \bigl|\{i<\eta_0:(\alpha,i)\in\operatorname{dom}(p)\}\bigr|
 \le|\operatorname{dom}(p)|<\eta_0 .
\]
Given $\xi<\alpha$, an unused $i$ allows the extension
$p\cup\{((\alpha,i),\xi)\}$. Thus for generic $G$ the function
$i\mapsto(\bigcup G)(\alpha,i)$ has domain $\eta_0$ and range $\alpha$.
The closure preserves $\eta_0$, so $\eta_0\le|\alpha|\le\eta_0$
in the extension. For conditions $p,q$ choose permutations
$\pi_{\alpha,i}$ of $\alpha$ sending $p(\alpha,i)$ to $q(\alpha,i)$
on the common domain. Acting by these permutations gives an automorphism
$\pi$ with
\[
 \pi(p)\res\bigl(\operatorname{dom}(p)\cap\operatorname{dom}(q)\bigr)
 =q\res\bigl(\operatorname{dom}(p)\cap\operatorname{dom}(q)\bigr),
 \qquad
 \pi(p)\cup q\le\pi(p),q .
\]
Here the union is a condition since its domain has size at most
$|\operatorname{dom}(p)|+|\operatorname{dom}(q)|<\eta_0$.
This proves weak homogeneity.

Suppose $\eta_1^{<\eta_0}=\eta_1$ and
$\xi^{<\eta_0}<\eta_1$ for every cardinal $\xi<\eta_1$.
There are $\eta_1$ singleton conditions at the coordinates
$(\alpha,0)$ for $2\le\alpha<\eta_1$. Since each graph has size
$<\eta_0$ and lies in $\eta_1\times\eta_0\times\eta_1$,
\[
 \eta_1\le|\C(\eta_0,\eta_1)|
 \le\left|[\eta_1\times\eta_0\times\eta_1]^{<\eta_0}\right|
 \le\eta_0\cdot\eta_1^{<\eta_0}=\eta_1 .
\]
For the $\eta_1$-chain condition, fix a sequence
$\langle p_\alpha:\alpha<\eta_1\rangle$ of conditions. There is a club
of $\alpha_0<\eta_1$ such that $\operatorname{dom}(p_\alpha)\subseteq
\alpha_0\times\eta_0$ for every $\alpha<\alpha_0$. Use the
closure points of
\[
 \alpha\longmapsto
 \sup\{\beta+1:(\exists i<\eta_0)\,(\beta,i)\in\operatorname{dom}(p_\alpha)\}
 <\eta_1 .
\]
At a point $\alpha_0$ of cofinality $\eta_0$ in this club, we have
\[
 \sup\{\beta+1:\beta<\alpha_0,\ 
       (\exists i<\eta_0)\,(\beta,i)\in\operatorname{dom}(p_{\alpha_0})\}
 <\alpha_0
\]
since the displayed set has size $<\eta_0$. Pressing down gives a
stationary set on which this supremum has a common value $\gamma$.
Put $\xi=\max\{|\gamma|,\eta_0\}<\eta_1$. The graphs of the
restrictions lie in $\gamma\times\eta_0\times\gamma$, so the
number of possible restrictions is at most
\[
 \left|[\gamma\times\eta_0\times\gamma]^{<\eta_0}\right|
 \le\eta_0\cdot\xi^{<\eta_0}=\xi^{<\eta_0}<\eta_1 .
\]
Choose $\alpha_0<\alpha_1$ in the stationary set with the same
restriction to $\gamma\times\eta_0$. By the club and pressing-down
properties,
\[
 \operatorname{dom}(p_{\alpha_0})\cap\operatorname{dom}(p_{\alpha_1})
 \subseteq \operatorname{dom}(p_{\alpha_1})\cap(\alpha_1\times\eta_0)
 \subseteq\gamma\times\eta_0 .
\]
The functions agree on the common domain, so
$p_{\alpha_0}\cup p_{\alpha_1}\le p_{\alpha_0},p_{\alpha_1}$.
When $\eta_1$ is inaccessible and $0<\zeta<\eta_0$, every
$\zeta$-sequence in $\eta_1$ has bounded range. Thus
\[
 \eta_1\le\eta_1^\zeta
 =\left|\bigcup_{\alpha<\eta_1}{}^\zeta\alpha\right|
 \le\eta_1\cdot\sup_{\alpha<\eta_1}2^{|\alpha|\cdot\zeta}
 \le\eta_1 .
\]
For $\xi<\eta_1$ we also have
$\xi^{<\eta_0}\le 2^{\max\{\xi,\eta_0\}}<\eta_1$.

\begin{defn}\label{expressions}
We use well-founded expressions for forcing orders. The trivial
order and $\C(\eta_0,\eta_1)$ for infinite ordinals $\eta_0<\eta_1$ are expressions.
From two expressions we may form a two-step iteration. From a
sequence of expressions indexed by a set $I$ of ordinals and a set
$E$ of infinite ordinals we may form an iteration with
Easton support as specified below. The constituent expressions, their
indices and $E$ are ground sets. Each factor is interpreted in the
extension by the earlier factors. The interpretation uses the same
ordinals and the same set $E$ throughout.
\end{defn}

We use ordinary forcing iterations, with stronger conditions
smaller. For the iteration on $I$ with bounds $E$, a support $s\subseteq I$
must have $s\cap\eta_{\mathrm E}$ bounded in $\eta_{\mathrm E}$ for every $\eta_{\mathrm E}\in E$.
The supports are taken in the universe of interpretation, with
the original list $E$. Each coordinate is a name forced by the greatest condition
of the initial segment to be a condition in the factor, and is the name of
the greatest element off the support. For $p\le q$ we require at each $i$ that
$p\res i\Vdash p_i\le q_i$. At each coordinate we identify names that the greatest
condition of the initial segment forces to be equal. The support consists of the
coordinates where the class of the name differs from that of the
greatest element.

Represent each equivalence class of total names over an initial segment
$P$ by its set of names of minimum rank.
Given a name $\dot L$ for the next order, let $D$ be the domain
of its underlying set name. For any total name $\dot x$, choose
a maximal antichain $A$ and a function $a:A\to D$ such that
$p\Vdash\dot x=a(p)$ for every $p\in A$. The mixture $\dot y$ of
$\langle a(p):p\in A\rangle$ along $A$ satisfies
\[
 p\Vdash\dot y=a(p)=\dot x\quad(p\in A),
 \qquad 1_P\Vdash\dot y=\dot x .
\]
Use a fixed mixing construction for each assignment in $\pow(P\times D)$.
This gives a set $\mathcal M$ of mixtures. If $P,\dot L\in V_\rho$
with $\rho$ inaccessible, put $\zeta=\max\{|P|,|D|,\aleph_0\}<\rho$.
Then
\[
 |\mathcal M|\le 2^{|P|\cdot|D|}\le 2^\zeta<\rho,\qquad
 \sup_{\dot y\in\mathcal M}\bigl(\rk(\dot y)+1\bigr)<\rho .
\]
Each mixture is formed from names and conditions in $V_\rho$.
The last inequality follows from regularity. The mixtures, their minimum-rank classes and the collection
of classes therefore belong to $V_\rho$. Induction on the
expression now gives the same presentation inside $V_\rho$ for an
expression in $V_\rho$, using absoluteness of atomic forcing.
At each stage one uses
$V_\rho[G]=V_\rho^{V[G]}$ for a forcing in $V_\rho$, by induction on ranks
using small names. A change to a forced equal name for the factor
leaves the classes unchanged. We represent a condition by its
nontrivial terms and their indices. Thus a condition with bounded
support in the preparation can have rank below its length.

\smallskip
\noindent\emph{Uniform interpretation.}
The interpretation of an expression $L$ in a set forcing
extension is obtained from a name constructed in the ground
model. Let $U$ be a set forcing.
For each occurrence of a subexpression of $L$ we specify the
forcing over which that subexpression is interpreted and the class
of equivalent total names for its interpretation. As above, each
class is represented by its members of minimum rank.

The whole expression is interpreted over $U$. Let $\dot P_i$ be
the $U$-name for the initial segment below $i$ in a sequence of factors.
The factor at $i$ is interpreted over $U*\dot P_i$. Partial evaluation
gives a $U$-name for a $P_i$-name for this factor. The rule for total
names in the $U$-extension then gives the next initial segment, and a limit
initial segment uses the prescribed supports in that extension. A two-step
iteration follows the same rule. A trivial order or a collapse is
interpreted by its defining formula.

Only set forcing for fixed formulas occurs in these definitions.
Induction on the tree of subexpressions, simultaneously for all
initial forcings $U$, proves existence and uniqueness up to forced
equality. At a sequence of factors the induction includes recursion
on its indices. The induction also shows that translating the
names along a Boolean isomorphism of initial forcings preserves
the interpreted order. Moreover, interpreting over $U*\dot L_0$
at $G*H$ gives the same order as interpreting over $(\dot L_0)_G$
at $H$ in $V[G]$. For the first assertion the already identified
initial segments extend the isomorphism to the forcing at the next
coordinate. For the second
assertion identify $(U*\dot L_0)*\dot P_i$ with
$U*(\dot L_0*\dot P_i)$ at the next factor. The induction hypotheses
for this factor give equality after every $P_i$-generic, hence forced
equality of the factor names. The support rule gives the same
initial segments at limits. The trivial context gives the required
interpretation. If $U,L\in V_\rho$ with $\rho$ inaccessible, the
same recursion stays in $V_\rho$ by the bounds above. This proves
absoluteness for that rank.

The greatest element is part of the structure of each order.
The resulting preorders are separative. If $p\le q$ fails at $i$,
choose $r\le p\res i$ with $r\Vdash p_i\nleq q_i$.
By separativity choose a total name $\dot u$ with
\[
 r\Vdash \dot u\le p_i\ \land\ \dot u\perp q_i .
\]
The condition with restriction $r$ below $i$, term $\dot u$ at $i$,
and terms $p_j$ for $j>i$ is below $p$ and incompatible with $q$.
Isomorphisms of Boolean completions preserve density and chain
conditions. Closure assertions below refer to the presentations
given by the expressions.

\begin{lem}\label{iteration}
Let $P$ be the interpretation of an expression from
Definition~\ref{expressions}. In an iteration the support bounds
are fixed ground ordinals, with full support when $E=\varnothing$.
\begin{enumerate}
\item $P$ is weakly homogeneous.
\item If $\eta_{\mathrm{cl}}$ is regular, the support rule allows unions of fewer than $\eta_{\mathrm{cl}}$
supports and each stage is forced $<\eta_{\mathrm{cl}}$-directed closed, then
the iteration is $<\eta_{\mathrm{cl}}$-directed closed.
\item Suppose an initial part $R$ of an iteration has a dense
set of size at most $\eta_{\mathrm d}$ and each support bound for the
remaining indices is a regular cardinal $>\eta_{\mathrm d}$. Suppose also
that the supports on the two parts can be joined by finite
union. The quotient after $R$ is forcing equivalent to the
remaining expression interpreted over $R$, with its support bounds.
The equivalence is the usual evaluation of names and preserves
all earlier restrictions.
\end{enumerate}
\end{lem}
\begin{proof}
For (i), argue by induction on the expressions. The trivial order and
the collapses are weakly homogeneous. In an iteration, the name of
each factor is invariant up to forced equality under automorphisms
of the initial segment. Indeed, it is defined in the extension by the fixed
ground expression, and the automorphism fixes check names.
For an iteration and two conditions $p,q$, recursively construct
an automorphism $\pi_i$ of the initial segment below $i$, translating names on
that initial segment. Let $P_i$ be the initial segment of the iteration. At $i$, weak
homogeneity and invariance of the factor name give names
$\dot\pi_i$ for a factor automorphism and $r_i$ for a common
extension with
\[
 1_{P_i}\Vdash r_i\le\dot\pi_i\bigl(\pi_i(p_i)\bigr),q_i .
\]
We use the greatest element as $r_i$ whenever both original terms
are greatest elements. The lower bound $r$ consequently satisfies
$\operatorname{supp}(r)\subseteq\operatorname{supp}(p)\cup
\operatorname{supp}(q)$ and $r\le\pi(p),q$, where $\pi$ is the
automorphism of the iteration obtained by combining the initial segment
translations with the factor automorphisms. The support bound
applies at limits and the inverse is obtained by the inverse
translations.

For (ii), let $\mathcal D$ be directed with
$|\mathcal D|<\eta_{\mathrm{cl}}$, and set
$s=\bigcup_{p\in\mathcal D}\operatorname{supp}(p)$.
Construct $r$ recursively. If $r\res i\le p\res i$ for all
$p\in\mathcal D$, then for $p,q\in\mathcal D$ choose
$t\in\mathcal D$ with $t\le p,q$. We have
\[
 r\res i\le t\res i,\qquad
 r\res i\Vdash t_i\le p_i,q_i,\qquad
 r\res i\Vdash|\{p_i:p\in\mathcal D\}|
                  \le|\check{\mathcal D}|<\check{\eta_{\mathrm{cl}}} .
\]
Choose $r_i$ so that $r\res i\Vdash r_i\le p_i$ for all
$p\in\mathcal D$, using the top otherwise and at $i\notin s$.
At limits $\operatorname{supp}(r)\subseteq s$ is allowed, and
$r\le p$ holds for every $p\in\mathcal D$.

For (iii), let $L$ be the part of the tail already identified. A
total name over $R*L$ for the
next term becomes, by partial evaluation, an $R$-name for a class of
$L$-names. Conversely, choose a name for a representative of that
class by the maximum principle and translate its evaluation back to
an $R*L$-name. These operations are inverse on classes. Equality in
all successive generics is precisely forced equality of the classes
over the initial segment. Applied below a condition, this argument preserves
and reflects the order. The translations commute with restriction.
At a limit, the support named by the initial segment is contained in an
allowed ground-model support. Indeed, if $r$ forces that $\dot s$
is allowed, put $s_r=\{i:(\exists r'\le r)\,r'\Vdash\check i\in\dot s\}$.
For each support bound $\eta_{\mathrm E}$, choose a maximal antichain
$A$ below $r$ and bounds $\beta_t<\eta_{\mathrm E}$ for $t\in A$
such that $t\Vdash\dot s\cap\eta_{\mathrm E}\subseteq\check\beta_t$.
Since $|A|\le\eta_{\mathrm d}<\eta_{\mathrm E}$ and $\eta_{\mathrm E}$
is regular,
\[
 s_r\cap\eta_{\mathrm E}\subseteq\sup_{t\in A}\beta_t
 <\eta_{\mathrm E}.
\]
Hence $s_r$ is an allowed ground support. On this support
translate each name back along the preceding equivalence, using
the top off $r$. The restriction $r$ to the earlier stages is left unchanged, so the inverse
up to mutual extension induces the equivalence of the quotients.
\end{proof}

Fix $g$ from Lemma~\ref{anticipate}. A Mahlo cardinal is an
inaccessible cardinal below which the inaccessibles form a stationary
set. A closure point of $h:\kappa_{\mathrm M}\to V_{\kappa_{\mathrm M}}$ is an ordinal
$\gamma\le \kappa_{\mathrm M}$ with $h\im\gamma\subseteq V_\gamma$.

All stages at or below $\omega$ are trivial. This lower bound is
fixed by the embeddings below. For $\kappa_{\mathrm M}=\kappa$ and $h=g$, or for their
images, define $\PP(\kappa_{\mathrm M})$ by an Easton support iteration. A stage
$\gamma<\kappa_{\mathrm M}$ can be nontrivial only when $\gamma>\omega$ is Mahlo
and $h\im\gamma\subseteq V_\gamma$. At such a stage use $A$ if
$h(\gamma)=(A,\beta)$ with $A$ a forcing expression which
$\PP(\gamma)$ forces to be $<\gamma$-directed closed. Use the
trivial forcing in every other case. Here $\PP(\gamma)$ is the
initial segment with parameter $h\res\gamma$. The support bounds are all
infinite ground regular cardinals through $\kappa_{\mathrm M}$, including $\kappa_{\mathrm M}$.
We also write $\PP(\kappa_{\mathrm M})$ for this construction at a Mahlo closure
point $\kappa_{\mathrm M}$ of a longer parameter. Since the stage expressions are
selected in the ground model, the preparation is itself a forcing
expression.

\begin{lem}\label{mahlocc}
If $\kappa_{\mathrm M}$ is a Mahlo closure point of the parameter $h$ in the
construction of $\PP(\kappa_{\mathrm M})$, then $|\PP(\kappa_{\mathrm M})|\le \kappa_{\mathrm M}$, $\PP(\kappa_{\mathrm M})$ is
$\kappa_{\mathrm M}$-cc and $\PP(\kappa_{\mathrm M})\Vdash {\kappa_{\mathrm M}}^{<\kappa_{\mathrm M}}=\kappa_{\mathrm M}$.
\end{lem}
\begin{proof}
Each proper initial segment belongs
to $V_{\kappa_{\mathrm M}}$, by the bounds on names above, and supports are
bounded at $\kappa_{\mathrm M}$. For any $p$ there is $\xi<\kappa_{\mathrm M}$
with $\operatorname{supp}(p)\subseteq\xi$, in which case $p=p\res\xi$
as a set of nontrivial coordinates. Thus
\[
 \PP(\kappa_{\mathrm M})\subseteq V_{\kappa_{\mathrm M}},
 \qquad
 |\PP(\kappa_{\mathrm M})|\le |V_{\kappa_{\mathrm M}}|=\kappa_{\mathrm M}.
\]
For the chain condition, fix a sequence
$\langle p_\xi:\xi<\kappa_{\mathrm M}\rangle$ and a bijection $d:\kappa_{\mathrm M}\to V_{\kappa_{\mathrm M}}$.
Write $P_\xi$ for the initial segment of length $\xi$. For $\xi<\kappa_{\mathrm M}$,
the four quantities
\[
 \rk(P_\xi)+1,\qquad
 \sup\operatorname{supp}(p_\xi)+1,\qquad
 \rk(d(\xi))+1,\qquad
 \sup\{\zeta+1:d(\zeta)\in V_\xi\}
\]
are below $\kappa_{\mathrm M}$. For the fourth bound use
$|d^{-1}[V_\xi]|=|V_\xi|<\kappa_{\mathrm M}$ and regularity.
At a common limit closure point $\alpha$ of the four maps,
$P_\xi\in V_\alpha$ and $\operatorname{supp}(p_\xi)\subseteq\alpha$
for $\xi<\alpha$. Moreover,
\[
 d\im\alpha\subseteq V_\alpha
 =\bigcup_{\xi<\alpha}V_\xi
 \subseteq d\im\alpha .
\]
For inaccessible $\alpha$ in the club of these closure points,
choose $\xi<\alpha$ with $\operatorname{supp}(p_\alpha)\cap\alpha
\subseteq \xi$. Then
$p_\alpha\res\alpha=p_\alpha\res\xi\in P_\xi\subseteq V_\alpha$.
The set of these $\alpha$ is stationary. Press down
$\alpha\mapsto d^{-1}(p_\alpha\res\alpha)<\alpha$ to find two
indices $\alpha<\alpha'$ with the same restriction. Now
\[
 \operatorname{supp}(p_\alpha)\subseteq\alpha',\qquad
 \operatorname{supp}(p_{\alpha'})\cap\alpha'
   =\operatorname{supp}(p_\alpha)\cap\alpha .
\]
Thus the conditions agree on the common support and
$p_\alpha\cup p_{\alpha'}\le p_\alpha,p_{\alpha'}$.
Consequently $\kappa_{\mathrm M}$ remains regular. For each
$\xi<\kappa_{\mathrm M}$, a name for a sequence in $\kappa_{\mathrm M}$
of length $\xi$ can be given by a $\xi$-sequence of labeled
antichains of size $<\kappa_{\mathrm M}$. The labeled antichains
belong to
$[\PP(\kappa_{\mathrm M})\times\kappa_{\mathrm M}]^{<\kappa_{\mathrm M}}$.
By inaccessibility in $V$,
\[
 \left|[\PP(\kappa_{\mathrm M})\times\kappa_{\mathrm M}]
                  ^{<\kappa_{\mathrm M}}\right|
 \le\kappa_{\mathrm M}\cdot(\kappa_{\mathrm M})^{<\kappa_{\mathrm M}}
 =\kappa_{\mathrm M}.
\]
For each $\xi<\kappa_{\mathrm M}$ the number of codes is at most
$(\kappa_{\mathrm M})^\xi\le\kappa_{\mathrm M}$ in the ground model.
Evaluating these names gives, in the extension,
\[
 \kappa_{\mathrm M}=|{}^1\kappa_{\mathrm M}|
 \le (\kappa_{\mathrm M})^{<\kappa_{\mathrm M}}
 =\sup_{\xi<\kappa_{\mathrm M}}|{}^\xi\kappa_{\mathrm M}|
 \le\kappa_{\mathrm M} .
\]
\end{proof}

\section{The iteration and the list of cardinals}\label{step}

Set $\mu=(\kappa^+)^V$, the bound in the local partition relations.
For an inaccessible $\lambda_*$ with $(2^\kappa)^V<\lambda_*<\Omega$, the initial
forcing and list are
\[
        \PP(\kappa)*\C(\mu,\lambda_*),\qquad \Gamma=\langle \kappa,\mu,\lambda_*\rangle .
\]
By Lemma~\ref{mahlocc}, $\PP(\kappa)$ is $\kappa$-cc and has size at most
$\kappa$. It preserves $\kappa$ and $\kappa^+$ and leaves $\lambda_*$ inaccessible.
The nice $\PP(\kappa)$-names for subsets of $\kappa$ are coded in $V$ by
subsets of $\kappa\times\PP(\kappa)$, so their number is at most
\[
  2^{|\kappa\times\PP(\kappa)|}
  \le 2^{\kappa\cdot\kappa}=2^\kappa .
\]
Write $U$ for the $\PP(\kappa)$-extension and $U'$ for its
extension by $\C(\mu,\lambda_*)$. Since $\kappa<\mu$, closure gives
\[
 \pow(\kappa)^{U'}=\pow(\kappa)^U,\qquad
 \mu\le (2^\kappa)^V<\lambda_*,\qquad |(2^\kappa)^V|^{U'}=\mu .
\]
The evaluations in $U$ of the names just counted therefore
enumerate all subsets of $\kappa$ in $U'$. In $U'$, Cantor's theorem
and preservation of $\mu$ give
\[
  \mu\le 2^\kappa\le |(2^\kappa)^V|=\mu .
\]
The collapse is $\lambda_*$-cc of size $\lambda_*$ and makes
$\lambda_*=\mu^+$. Before the collapse, a nice name for a subset of $\mu$
is a sequence of $\mu$ antichains of size less than $\lambda_*$. The
number of such sequences is at most
\[
  \bigl(\lambda_*^{<\lambda_*}\bigr)^\mu
  =\lambda_*^\mu=\lambda_* ,
\]
using $\lambda_*^{<\lambda_*}=\lambda_*$ and $\mu<\lambda_*$. Hence
$\lambda_*=\mu^+\le 2^\mu\le\lambda_*$ after the collapse. The combined
forcing is $\lambda_*$-cc. A name for an enumeration of the collapse
of length $\lambda_*$ gives a dense presentation of size at most
$|\PP(\kappa)|\cdot\lambda_*\le\kappa\cdot\lambda_*=\lambda_*$.
In $U'$ the collapsed interval and preservation of $\lambda_*$
give
\[
 [\kappa,\lambda_*]\cap\mathrm{Card}^{U'}
 =\{\kappa,(\kappa^+)^{U'},((\kappa^+)^+)^{U'}\}
 =\{\kappa,\mu,\lambda_*\},
\]
and all three entries are regular.

A full-support iteration indexed by $i<\Omega$ follows the initial
forcing. At every stage the two factors in \eqref{prod} form a
\emph{block} and append the full image of the current list. At a
nonzero limit the current list is the union of the preceding lists
with four additional entries given by the two collapses in
Section~\ref{limits}. An internal Easton iteration is a single
factor of the outer iteration.

Immediately before a block, let $\QQ=\PP(\kappa)*A$ be the forcing so
far and $\lambda$ the last entry of $\Gamma$. The induction maintains the
following assertions.
\begin{enumerate}

\item $\PP(\kappa)$ forces $A$ to be $<\kappa$-directed closed. The forcing $\QQ$ is $\lambda$-cc of density at most $\lambda$. The ordinal $\lambda$ is regular in the ground model.
\item In the $\QQ$-extension the list $\Gamma$ enumerates all cardinals in $[\kappa,\lambda]$ in increasing order. Its last three entries are regular. $\GCH$ holds at every entry below $\lambda$.
\item In the $\QQ$-extension every singular entry $\eta$ has an infinite uniform bound $\nu$ with $\kappa\le\nu<\eta$. In particular each such entry is a strong limit, by $\GCH$ throughout $[\kappa,\eta)$ and $2^\kappa=\kappa^+<\eta$.
\item After any completed block with top $\lambda_i$, every further quotient, including at limit cuts, has a $<\lambda_i$-directed closed presentation in the extension by that block.

\end{enumerate}

Initially $A$ is the one-term sequence with entry $\C(\mu,\lambda_*)$.
We keep the preparation and the subsequent factors as separate
coordinates of one outer iteration. Lemma~\ref{iteration}(iii)
identifies the iteration up to each stage with $\PP(\kappa)*A$ by
translation of total names. For full supports every index is
allowed. A name for the whole tail gives a tuple of names for
its terms and conversely, using the top for omitted terms.
Equality of the tuples is forced exactly when it is forced at
each coordinate. This gives the identification respecting
earlier restrictions. The closure assertions concern the displayed
tail expressions.

At every stage below $\Omega$ the expression, the order it defines
and the list belong to $V_\Omega$. If $\mathcal A$ is the collection
of constituents of the expression, then $|\mathcal A|<\Omega$ and
\[
  \sup_{x\in\mathcal A}\bigl(\rk(x)+1\bigr)<\Omega
\]
by regularity of $\Omega$. Section~\ref{preparation} gives the rank
bound for the names.
Before taking the next embedding choose an inaccessible
$\beta$ such that, at stage $i$,
\[
  \max\{\lambda,i,\rk(A),\rk(\QQ),\rk(\Gamma)\}<\beta<\Omega .
\]

At a successor step, two applications of Lemma~\ref{anticipate}
to $(A,\beta)$ give
$k:V_{\rho_k}\to V_{\sigma_k}$ and $j:V_\rho\to V_\sigma$, both with
critical point $\kappa$. The second application uses $\sigma_k$ as a bound,
so
\[
    \beta<\rho_k<k(\kappa)<\sigma_k<\rho<j(\kappa),\qquad
    k(g)(\kappa)=j(g)(\kappa)=(A,\beta).
\]
All four heights are inaccessible below $\Omega$. In particular,
$\rk(k)<\sigma_k+\omega<\rho$, so $k\in V_\rho$. Put
\[
 \theta=j(\kappa),\qquad \lambda'=j(\lambda),\qquad \Gamma'=\Gamma{}^\frown j(\Gamma).
\]
These ordinals satisfy
\begin{equation}\label{ranks}
 \lambda<\beta<\rho<\theta\le \lambda'<j(\beta)<j(\rho_k)<j(\sigma_k)<\sigma .
\end{equation}
In $j(\PP(\kappa))=\PP(\theta)$ the stage at $\kappa$ uses $A$, since
$j(g)\res\kappa=g$, $\kappa$ is Mahlo, and the induction hypothesis gives
the required closure of $A$ over $\PP(\kappa)$. For
$\kappa<\xi\le\beta$ we have
\[
 \rk\bigl(j(g)(\kappa)\bigr)=\rk((A,\beta))\ge\beta\ge\xi,\qquad
 j(g)(\kappa)\in j(g)\im\xi\setminus V_\xi .
\]
Thus these stages are trivial.
Let $T_0$ be the expression of the already selected stages in
$(\kappa,\theta)$, retaining their indices and the support
bounds in $(\beta,\theta]$ and omitting the trivial stages at or below
$\beta$. The stage expressions are fixed in $V$ and interpreted in
the successive extensions. Put
\[
   B=j(A),\qquad T=T_0*B,\qquad M=\C(\lambda,\theta).
\]
The initial segment through stage $\kappa$ has a dense set of size at
most $\lambda<\beta$.
All remaining support bounds exceed $\beta$ and are regular in $V$.
By Lemma~\ref{iteration}(iii) we have
\begin{equation}\label{blocks}
   \PP(\theta)\simeq\QQ*T_0,\qquad
   \SSS=j(\QQ)=\PP(\theta)*B\simeq\QQ*T .
\end{equation}
The stages of $j(\PP(\kappa))=\PP(\theta)$ below $\kappa$ form
$\PP(\kappa)$, and the factor at stage $\kappa$ is $A$. Concatenation of
conditions identifies $\QQ=\PP(\kappa)*A$ with the initial segment
through stage $\kappa$, including that stage.
We use $\simeq$ for a forcing equivalence given by an isomorphism
of Boolean completions. In the second equivalence in~\eqref{blocks}
we first factor $\PP(\theta)$ and then use the corresponding
translation of the name for $B$. This choice preserves the
restrictions of generics to the indicated initial segments. Define
\begin{equation}\label{prod}
 A'=A{}^\frown\langle T,M\rangle,\qquad
 \QQ'=\PP(\kappa)*A'\simeq\SSS*M=j(\QQ)*\C(\lambda,\theta).
\end{equation}
In particular $M$ is computed in the $\SSS$ extension.
Each $A'$ is again an expression. The bounds
\[
 \max\{\rk(j(A)),\rk(j(\QQ)),\rk(T_0),\lambda,\theta\}<j(\beta)
\]
follow from the choice of $\beta$, from \eqref{ranks}, and from
the construction of $T_0$ as a restriction of the expression
for $\PP(\theta)$. Since $j(\beta)$ is inaccessible, the
expressions and orders in \eqref{prod} belong to $V_{j(\beta)}$.

Since $T$ and $M$ are the next two coordinates of the full-support
sequence $A'$, the support rule on earlier coordinates is unchanged.

\begin{lem}\label{cardinals}
Suppose the four assertions of Section~\ref{step} hold immediately
before a block, with incoming top $\lambda$. Let $\theta=j(\kappa)$,
$\lambda'=j(\lambda)$ and $\Gamma'=\Gamma{}^\frown j(\Gamma)$, and form
$\SSS=j(\QQ)\simeq\QQ*T$ and
$\QQ'\simeq\SSS*M$ with $M=\C(\lambda,\theta)$ by
\eqref{blocks}--\eqref{prod}. Over $\QQ$ the presentation $T*M$
is $<\lambda$-directed closed. The order $\SSS$ preserves the entries
of $\Gamma$ and forces $\theta^{<\theta}=\theta$. The order $\QQ'$
forces $2^\lambda=\lambda^+=\theta$, and the four assertions hold for
$\QQ',\Gamma'$ with top $\lambda'$.
\end{lem}
\begin{proof}
Let $D_0\subseteq\QQ$ be dense with $|D_0|\le\lambda$. In $V$, for
every infinite $\xi<\theta$ the codes for nice names of subsets
of $\xi$ over $D_0$ satisfy
\[
 \bigl|\pow(\xi\times D_0)\bigr|
 = 2^{|\xi|\cdot|D_0|}
 \le 2^{\max\{|\xi|,\lambda\}}<\theta .
\]
For every ground regular $\eta\ge\beta$, each antichain of $\QQ$
has size $\le|D_0|\le\lambda<\beta\le\eta$: pick a distinct dense
condition below each member of the antichain. Thus $\QQ$ preserves
the regularity of each such $\eta$, including $\theta$. Together
with the bound on nice names, this proves that $\theta$ remains
inaccessible. Each nontrivial stage
$\gamma>\beta$ of $T_0$ is forced to be $<\gamma$-directed closed.
If $\langle s_\zeta:\zeta<\xi\rangle$ is a sequence of supports with
$\xi<\beta$ and $\eta_{\mathrm E}$ is a remaining support bound, then
\[
  \sup\Bigl(\eta_{\mathrm E}\cap\bigcup_{\zeta<\xi}s_\zeta\Bigr)
  =\sup_{\zeta<\xi}\sup(\eta_{\mathrm E}\cap s_\zeta)
  <\eta_{\mathrm E}.
\]
The last inequality follows because $\eta_{\mathrm E}$ is regular
and $\xi<\beta<\eta_{\mathrm E}$. Lemma~\ref{iteration}(ii) makes
$T_0$ $<\beta$-directed closed. After $T_0$,
$B$ is $<\theta$-directed closed by elementarity. Since $\beta$ remains regular through $T_0$, $T$ is
$<\beta$-directed closed. In particular $\lambda$ remains regular.
The collapse $M$ is $<\lambda$-directed closed in this extension,
so $T*M$ has the same closure. Hence $A'$ is forced
$<\kappa$-directed closed over $\PP(\kappa)$.

If $\alpha$ is inaccessible and $P\in V_\alpha$, then every
antichain $C\subseteq P$ has $\rk(C)\le\rk(P)<\alpha$.
For $\xi,\zeta<\alpha$, the nice names for subsets of
$\xi\times\zeta$ can be coded by subsets of $\xi\times\zeta\times P$.
In particular the codes have rank at most
$\max\{\xi,\zeta,\rk(P)\}+\omega<\alpha$. Thus the computations of
cardinals, cofinalities and power sets used here agree with those
in the full extension. The closure assertions are likewise absolute,
since the relevant families of conditions have names in this rank.

The old entries survive $T$ by its closure. In $\SSS=j(\QQ)$
the interval $[\theta,\lambda']$ has exactly the image entries, with
the claimed regularity and GCH, by elementarity. Also $\SSS$
is $\lambda'$-cc with a dense set of size at most $\lambda'$. The initial
$\PP(\theta)$ forces $\theta^{<\theta}=\theta$ and $B$ preserves
this equality.

Since $T$ adds no sequences of length $<\beta$ over $\QQ$,
each set ${}^{<\lambda}\xi$ with $\xi<\theta$ is the same in the
$\QQ$- and $\SSS$-extensions. In the former, coding functions by
their graphs gives
\[
  |{}^{<\lambda}\xi|\le 2^{|\lambda\times\xi|}<\theta .
\]
This bound remains valid in the latter, where $\theta$ is still
a cardinal.
Since $\theta=|{}^1\theta|\le\theta^{<\lambda}\le
\theta^{<\theta}=\theta$, the collapse
$M=\C(\lambda,\theta)$ is $\theta$-cc of size $\theta$.
It preserves regularity at $\lambda$ by closure and at $\theta$
by the chain condition. It also makes $|\xi|=\lambda$
for $\lambda\le\xi<\theta$, so $\theta=\lambda^+$.
Hence the cardinals from the two lists remain cardinals.
A nice name for a subset of $\lambda$ is given by $\lambda$
antichains of size $<\theta$. There are at most
$(\theta^{<\theta})^\lambda=\theta^\lambda=\theta$ such sequences
in the $\SSS$-extension. In the $M$-extension, Cantor's theorem gives
\[
  \theta=\lambda^+\le 2^\lambda\le\theta .
\]
For each cardinal $\eta\ge\theta$, the number of codes for nice
names for subsets of $\eta$ in the $\SSS$-extension is at most
\[
 |\pow(\eta\times M)|=2^{\eta\cdot|M|}=2^{\eta\cdot\theta}=2^\eta .
\]
The $\theta$-chain condition preserves $\eta$ and its successor.
Thus at an image entry $\theta\le\eta<\lambda'$ we get
\[
  \eta^+\le 2^\eta\le (2^\eta)^{V[H]}=\eta^+
  \qquad\text{in } V[H][G_M],
\]
where $H$ is $\SSS$-generic and $G_M$ is $M$-generic. If $G_\QQ$
is the induced $\QQ$-generic, the closure of $T*M$ yields
$\pow(\xi)^{V[G_\QQ]}=\pow(\xi)^{V[H][G_M]}$ for all $\xi<\lambda$.
A name for a function of length $\xi<\theta$ into $\theta$ uses
$\xi$ antichains of size $<\theta$ with assigned values below $\theta$.
The number of such codes in $V[H]$ is at most
\[
  \bigl((|M|\cdot\theta)^{<\theta}\bigr)^{|\xi|}
  =\theta^{|\xi|}\le \theta .
\]
Consequently, after $M$,
\[
  \theta=|{}^1\theta|\le \theta^{<\theta}
  \le \theta\cdot\theta=\theta .
\]

The induction hypothesis on uniform bounds is the forcing assertion
\[
 1_{\QQ}\Vdash\forall \eta\in\operatorname{ran}(\check \Gamma)\ 
 [\eta\text{ singular}\Longrightarrow
  (\exists\nu\text{ cardinal})(\check \kappa\le\nu<\eta\ \land\ \UB(\eta,\nu))],
\]
where $\UB(\eta,\nu)$ is defined in Section~1. The assertion is
absolute for the source rank of $j$. The forcing
lies inside an inaccessible rank, and every subset of
$[\eta]^{<\omega}\times \eta$, of $\eta$, or of $\eta\times \eta$ has a nice name
there. These sets suffice for colorings, witnesses, and the
cardinality and cofinality comparisons. The same argument applies
in the target rank to $j(\QQ)$ and $j(\Gamma)$. Elementarity therefore gives
in the full $\SSS$-extension
\[
 \forall \eta\in\operatorname{ran}(j(\Gamma))\
 [\eta\text{ singular}\Longrightarrow
  (\exists\nu\text{ cardinal})(\theta\le\nu<\eta\ \land\ \UB(\eta,\nu))].
\]

Each singular image entry $\eta$ is a limit cardinal. The copied
$\GCH$ assertion gives, for each cardinal $\xi<\eta$ in the
$\SSS$-extension,
\[
  2^\xi\le 2^{\max\{\xi,\theta\}}
  =\max\{\xi,\theta\}^+<\eta.
\]
Thus $\eta$ is a strong limit. For $\theta\le\nu<\eta$ the bound
$|M|=\theta\le\nu<\nu^+$ yields the chain condition needed in
Lemma~\ref{preserve}. The $\theta$-chain condition preserves
regularity at all regular image entries, which are $\ge\theta$.
If $\eta$ is an old singular entry, then $\eta<\lambda$. In
$V[G_\QQ]$ the colorings on $\fin\eta$ with values in $\eta$
are subsets of $\fin\eta\times\eta$, and
\[
 |\fin\eta\times\eta|=|\fin\eta|\cdot\eta=\eta\cdot\eta=\eta<\lambda .
\]
The $<\lambda$-directed closure of $T*M$ therefore preserves
these colorings and the old bounds. This proves the inductive
assertion for $\Gamma'$.

If $\Gamma$ has length $\alpha$, then
\[
  \operatorname{otp}(\operatorname{dom}(\Gamma'))
  =\operatorname{otp}(\operatorname{dom}(\Gamma))
   +\operatorname{otp}(\operatorname{dom}(j(\Gamma)))
  =\alpha+j(\alpha).
\]
Write $\alpha=\alpha_0+3$. For $r<3$, the old entry in position
$\alpha_0+r$ corresponds to the entry
\[
 (j(\Gamma))(j(\alpha_0)+r)=j(\Gamma(\alpha_0+r)),
 \qquad j(\alpha)=j(\alpha_0)+3.
\]
The new top $\lambda'$ is regular in the ground model by
elementarity. The chain condition for $\QQ'$ follows
from the $\lambda'$-chain condition for $\SSS$ and the $\theta$-chain
condition for $M$. Let $D\subseteq\SSS$ be dense with $|D|\le\lambda'$
and let $\dot e$ name a surjection from $\theta$ onto $M$.
Given $(p,\dot m)\in\SSS*M$, choose $p_0\le p$ and
$\xi<\theta$ with $p_0\Vdash\dot e(\xi)=\dot m$. Choose
$q\in D$ with $q\le p_0$. Then
\[
 (q,\dot e(\xi))\le(p,\dot m),\qquad
 \bigl|\{(q,\dot e(\xi)):q\in D,\ \xi<\theta\}\bigr|
 \le|D|\cdot\theta\le\lambda'\cdot\theta=\lambda' .
\]

If $\lambda_h$ is the top of an earlier completed block, then
$\lambda_h\le\lambda$. The new two-factor tail $T*M$ is therefore
$<\lambda_h$-directed closed in the $\QQ$-extension. Full support
allows the union of any family of the outer supports, so
Lemma~\ref{iteration}(ii) gives the required closure from
block $h$ through the new block.
\end{proof}

The local arguments use only blocks $i\ge 1$. Denote the tops
immediately before and after block $i$ by $\lambda_i^-$ and $\lambda_i$.
Let $\upsilon_i$ be the third entry from the end of the incoming
list. If $j_i$ is the embedding used for this block, put
$\theta_i=j_i(\kappa)$, $\delta_i=j_i(\upsilon_i)$ and let $\Delta_i$ be
the successor cardinal of $\delta_i$ in the block extension. The
last three entries of the image list are $\delta_i,\Delta_i,\lambda_i$.
Consequently
\[
 \theta_i\le \delta_i,\qquad 2^{\delta_i}=\Delta_i<\lambda_i,\qquad
 2^{\Delta_i}=\lambda_i,\qquad \theta_i^{<\theta_i}=\theta_i .
\]
All further quotients are $<\lambda_i$-closed and preserve
$\lambda_i$. If $U$ is the extension by block $i$ and $U'$ is a
later stage extension, the inequalities
$\theta_i\le\delta_i<\Delta_i<\lambda_i$ give
\[
 \pow(\delta_i)^{U'}=\pow(\delta_i)^U,\qquad
 \pow(\Delta_i)^{U'}=\pow(\Delta_i)^U,\qquad
 ({}^{<\theta_i}\theta_i)^{U'}=({}^{<\theta_i}\theta_i)^U .
\]
Thus the displayed power equalities persist.
Also $\sup_{h<i}\lambda_h\le\lambda_i^-<\theta_i$. If $i=h+1$, then
$\upsilon_i=\delta_h\ge\theta_h$, with $\delta_0$ defined from the
first image in the same way. At a nonzero limit $i$, the third
entry from the end is the first of the three successors appended
after $\Lambda_i=\sup_{h<i}\lambda_h$, so
$\lambda_h<\Lambda_i<\upsilon_i$ for all $h<i$.
For each $h<\iota$, where $\iota$ is a limit stage, choose $i>h+1$
from a cofinal set $I\subseteq\iota$. If $i=l+1$, then
\[
  \lambda_h\le\lambda_l^-<\theta_l\le\delta_l=\upsilon_i .
\]
Otherwise $i$ is a nonzero limit and again $\lambda_h<\upsilon_i$.
Together with $\upsilon_i<\lambda_i$, this gives
\[
  \sup_{h<\iota}\lambda_h\le\sup_{i\in I}\upsilon_i
  \le\sup_{i\in I}\lambda_i\le\sup_{h<\iota}\lambda_h .
\]

\section{The local partition relations}\label{transfersec}

The application of Lemma~\ref{selection} at a limit uses the
partition relation proved here and the families of
Definition~\ref{choices} constructed in Section~\ref{liftsec}.

Fix a block $i\ge1$ of Section~\ref{step}, with embeddings $k,j$
and factorizations \eqref{blocks} and \eqref{prod}. Write
$\lambda=\lambda_i^-$ and $\lambda'=\lambda_i$, and suppress the index $i$ on
$\upsilon,\theta,\delta,\Delta$. Thus
\[
        \mu\le\upsilon<\lambda<\theta\le \delta<\Delta<\lambda'.
\]
As in \eqref{blocks}, put $B=j(A)$.

Suppose $v:V_\rho\to V_\sigma$ lifts through a forcing
$R$ with source generic $G_R$ and target generic $H_v$ for $v(R)$.
Let $L$ be the next source factor, with generic $G_L$. Assume
the target extension contains $G_L$ and the image of a directed
base $D$ for $G_L$ under the lift $v^*$. If the next target factor
is $<\eta_{\mathrm{cl}}$-directed closed and
$|v^*\im D|\le\eta_{\mathrm d}<\eta_{\mathrm{cl}}$, take a lower
bound $m$ for $v^*\im D$. For each $t\in G_L$, choose $d\in D$
with $d\le t$. Then
\[
  m\le v^*(d)\le v^*(t),
\]
so every target generic containing $m$ contains $v^*(t)$.

In the applications below the ranks have inaccessible heights
above the forcings, and the target extension contains the source
generics. For any set $N\in V_\rho$
of names, the graph of the restriction satisfies
\[
 v\res N\subseteq N\times v(N),\qquad
 \rk(v\res N)\le\max\{\rk(N),\rk(v(N))\}+3<\sigma .
\]
Choose a dense set $D_0$ in $R*L$ of size at most
$\eta_{\mathrm d}$. The evaluations of the last coordinates of
$D_0\cap(G_R*G_L)$ form a directed base for $G_L$. Indeed, for
each $p\in G_R*G_L$ the set
\[
 \{q\in R*L:q\perp p\}\cup\{q\in D_0:q\le p\}
\]
is dense. Its intersection with $G_R*G_L$ gives
$q\in D_0\cap(G_R*G_L)$ with $q\le p$. Taking $p$ to be a common
extension in the generic proves directedness as well. Choose
a representative of each term class occurring in $D_0$.
The ground enumeration of $D_0$ and the restriction of $v$ to
its term names give the following bound in the target:
\[
 \left|\{v(\dot t)^{H_v}:(p,\dot t)\in D_0\cap(G_R*G_L)\}\right|
 \le |D_0|\le\eta_{\mathrm d}.
\]
If $\pi$ is a Boolean isomorphism giving a factorization, then
$v(\pi)$ gives the corresponding factorization in the target and
transports the filter inclusion between the two presentations.
Once the target generic $H_v$ contains $v\im G$, the lifting criterion
\cite[Proposition~9.1]{cummings} gives the elementary lift
$\dot x^G\mapsto v(\dot x)^{H_v}$.

\begin{prop}\label{transfer}
For every block $i\ge1$ of Section~\ref{step}, the forcing
$\QQ'$ through that block forces $(\delta,\theta)\tr(\upsilon,\mu)$.
\end{prop}
\begin{proof}
Work with $\SSS=\PP(\theta)*B\simeq\QQ*T$. A
$\PP(\theta)$-generic supplies the source $\QQ$-generic
$G_0$ via \eqref{blocks}. Its restriction to $\PP(\kappa)$
satisfies $j(p)=p$ for each $p\in G_0\res\PP(\kappa)$, because
$\PP(\kappa)\subseteq V_\kappa$. Let $D$ be the directed base
for the source through $A$ obtained from the dense set in $\QQ$.
Write $D^*$ for its image under the lift through $\PP(\kappa)$.
In the target,
\[
 |D^*|\le\lambda<\theta,\qquad D^*\subseteq B.
\]
The $<\theta$-directed closure of $B$ supplies a master condition
$m\in B$ with $m\le d$ for every $d\in D^*$. Choose the $B$-generic
through $m$ and write $H$ for the resulting $\SSS$-generic.
The source and target filters satisfy
\[
     j\im G_0\subseteq H,\qquad
     \SSS=j(\QQ),\qquad H\res\QQ=G_0 .
\]
Consequently $j$ lifts to
\[
          j^*:V_\rho[G_0]\longrightarrow V_\sigma[H].
\]
The projection from~\eqref{blocks} lies in $V_{j(\beta)}\subset V_\sigma$,
so $G_0\in V_\sigma[H]$. Since $V_\rho\subset V_\sigma$, we have
$\dot x^{G_0}\in V_\sigma[H]$ for every $\QQ$-name
$\dot x\in V_\rho$. Hence $V_\rho[G_0]\subseteq V_\sigma[H]$.
For $\xi<\lambda$ the $<\beta$-directed closure of $T$ from
Lemma~\ref{cardinals} gives
\[
 ({}^\xi\lambda)^{V_\rho[G_0]}
 =({}^\xi\lambda)^{V[G_0]}
 =({}^\xi\lambda)^{V[H]}
 =({}^\xi\lambda)^{V_\sigma[H]}.
\]
The rank equalities use $\lambda<\rho<\sigma$. Thus no
cardinal at most $\lambda$ in the source is collapsed in the target.

We choose a single array of colorings: equality of the values at every
index transfers to equality at $(\upsilon,\mu)$ in the image array.
Following Eskew and Hayut \cite[Claim~18 and Lemma~21]{eh},
choose in $V_\rho[G_0]$ an array
\[
 {\bf f}=\langle f_{\upsilon_0,\tau_0}:\upsilon_0,\tau_0<\kappa\rangle,\qquad
              f_{\upsilon_0,\tau_0}:\fin\upsilon\longrightarrow \kappa .
\]
For cardinals $\upsilon_0,\tau_0<\kappa$, choose $f_{\upsilon_0,\tau_0}$
satisfying
\[
  \forall Y\in[\upsilon]^{\upsilon_0}\quad
  |f_{\upsilon_0,\tau_0}\im\fin Y|>\tau_0
\]
if such a coloring exists. Use the constant zero function in all
remaining cases.
Suppose $(\delta,\theta)\tr(\upsilon,\mu)$ fails in $V[H]$.
It then fails in $V_\sigma[H]$ by the full-rank calculation of
Lemma~\ref{cardinals}. In the target, $j^*(\upsilon)=\delta$,
$j^*(\kappa)=\theta$ and $\upsilon,\mu<\theta$. Applying
elementarity to the choice of the array gives
\[
 f^\star=(j^*({\bf f}))_{\upsilon,\mu}:\fin\delta\longrightarrow\theta,
 \qquad
 |f^\star\im\fin Y|>\mu\quad (Y\in[\delta]^\upsilon).
\]

In the source assign to $s\in\fin\upsilon$ the function
$p_s:\kappa\times \kappa\to \kappa$ given by $p_s(\upsilon_0,\tau_0)=f_{\upsilon_0,\tau_0}(s)$.
In the source the number of such functions satisfies
\[
 |\{p_s:s\in\fin\upsilon\}|
 \le\kappa^{\kappa\cdot\kappa}
 \le(2^\kappa)^\kappa
 =2^{\kappa\cdot\kappa}=2^\kappa=\mu.
\]
If $p_s=p_{s'}$, the source satisfies
$\forall \upsilon_0,\tau_0<\kappa\ (f_{\upsilon_0,\tau_0}(s)=f_{\upsilon_0,\tau_0}(s'))$. Hence the target satisfies
\[
  \forall \upsilon_0,\tau_0<\theta\quad
    j^*({\bf f})_{\upsilon_0,\tau_0}(j\im s)=j^*({\bf f})_{\upsilon_0,\tau_0}(j\im s').
\]
Taking $(\upsilon_0,\tau_0)=(\upsilon,\mu)$ gives $f^\star(j\im s)=f^\star(j\im s')$.
The target contains the bijection
$j\res\upsilon:\upsilon\longrightarrow j\im\upsilon$
and the source enumeration of $\{p_s:s\in\fin\upsilon\}$
by at most $\mu$ entries. The rule $p_s\mapsto f^\star(j\im s)$
is well defined by the preceding implication. Therefore in the target
\[
 j\im\upsilon\in[\delta]^\upsilon,\qquad
 [j\im\upsilon]^{<\omega}=\{j\im s:s\in\fin\upsilon\},\qquad
 |f^\star\im[j\im\upsilon]^{<\omega}|
 \le |\{p_s:s\in\fin\upsilon\}|\le\mu.
\]
This contradicts the choice of $f^\star$.

Some condition in $H$ forces the relation. If another condition
forced its negation, Lemma~\ref{iteration}(i) would give an
automorphism of $\SSS$ sending the first condition to one
compatible with the second. The automorphism fixes the ordinal
parameters, so $\SSS$ forces the relation.

In an arbitrary $\SSS$-extension, the remaining forcing $M$
has size $\theta$, is $\theta$-cc, and $\theta^{<\theta}=\theta$.
For a name $\dot\gamma$ forced to be below $\theta$, choose a maximal
antichain $A_{\dot\gamma}$ of conditions deciding $\dot\gamma$.
With $h(a)<\theta$ defined by $a\Vdash_M\dot\gamma=\check{h(a)}$,
the name is represented by the graph of $h$. This graph belongs
to $[M\times\theta]^{<\theta}$ since
$|\operatorname{graph}(h)|=|A_{\dot\gamma}|<\theta$. The number
of possible codes is at most
\[
 \big|[M\times\theta]^{<\theta}\big|
 \le\theta\cdot(|M|\cdot\theta)^{<\theta}
 =\theta\cdot\theta^{<\theta}=\theta.
\]
Fix a sequence $\langle\dot\gamma_\alpha:\alpha<\theta\rangle$
of representatives, allowing repetitions.

Suppose $p\Vdash_M\dot c:\fin \delta\to\theta$. For each $s\in\fin \delta$
extend its value name by $0$ off $p$, and let $d(s)$ be the least
$\alpha<\theta$ with $p\Vdash_M\dot c(\check s)=\dot\gamma_\alpha$.
Apply the relation just proved to $d:\fin \delta\to\theta$ and choose
$Y\in[\delta]^\upsilon$ with $|d\im\fin Y|\le \mu$. In any
$M$-generic extension by $G_M$ containing $p$, we have
\[
  \dot c^{G_M}\im\fin Y
  \subseteq\{\dot\gamma_\alpha^{G_M}:\alpha\in d\im\fin Y\},
  \qquad
  |\dot c^{G_M}\im\fin Y|\le |d\im\fin Y|\le\mu .
\]
The cardinals in this statement are preserved by Lemma~\ref{cardinals}.
\end{proof}

\section{The second lift and the choice of sections}\label{liftsec}

For the families in Definition~\ref{choices}, apply $j$ to
the embedding $k\in V_\rho$ and put
\begin{equation}\label{second}
        e=j(k):V_{j(\rho_k)}\longrightarrow V_{j(\sigma_k)}.
\end{equation}
The domain and target are full ranks. In $V_\rho$ the map $k$
has critical point $\kappa$, sends $\kappa$ above $\rho_k$, and satisfies
$k(g)(\kappa)=(A,\beta)$. Applying $j$ gives
\[
 \crit(e)=\theta,\qquad e(\theta)>j(\rho_k),\qquad
 e(j(g))(\theta)=(B,j(\beta)).
\]
The initial part below $\theta$ in
$e(\PP(\theta))$ is exactly $\PP(\theta)$, since
$e(j(g))\res\theta=j(g)$. Here $\theta$ is Mahlo and is a
closure point of $e(j(g))$. By elementarity $\PP(\theta)$
forces that $B$ is $<\theta$-directed closed. The stages below
$\theta$ form $\PP(\theta)$, and the factor at $\theta$ is $B$.
Thus $\SSS=\PP(\theta)*B$ is the initial segment of
$e(\PP(\theta))$ through stage $\theta$. For $\theta<\gamma\le j(\beta)$ we have
\[
 \rk\bigl(e(j(g))(\theta)\bigr)=\rk((B,j(\beta)))
 \ge j(\beta)\ge\gamma.
\]
Thus $e(j(g))(\theta)\notin V_\gamma$ and $\gamma$ is not a
closure point. These stages are trivial.

Write $T_0'$ for the remaining preparation, retaining the support
bounds above $j(\beta)$, and $T'=T_0'*e(B)$. Applying
Lemma~\ref{iteration}(iii) to this preparation gives
\begin{align}
 e(\PP(\theta))&\simeq\SSS*T_0',\label{early}\\
 e(\SSS)&=e(\PP(\theta))*e(B)\simeq\SSS*T'.\label{late}
\end{align}
The second factorization is induced by \eqref{early} and the
corresponding translation of the name for $e(B)$. The order
$\SSS$ has a dense subset of size at most $\lambda'$. If
$\eta_{\mathrm E}>j(\beta)$ is a remaining support bound, every
antichain $A_0$ of $\SSS$ satisfies
$|A_0|\le\lambda'<j(\beta)<\eta_{\mathrm E}$. Thus $\eta_{\mathrm E}$
remains regular after $\SSS$.
For a remaining support bound $\eta_{\mathrm E}>j(\beta)$ and a
family $\langle s_\xi:\xi<\zeta\rangle$ of supports with
$\zeta<j(\beta)$, regularity gives
\[
 \sup\!\left(\left(\bigcup_{\xi<\zeta}s_\xi\right)\cap\eta_{\mathrm E}\right)
 =\sup_{\xi<\zeta}\sup(s_\xi\cap\eta_{\mathrm E})<\eta_{\mathrm E}.
\]
Each nontrivial stage $\gamma$ of $T_0'$ has $\gamma>j(\beta)$.
Thus a directed family of size less than $j(\beta)$ satisfies the
stagewise size restriction, and the preceding inequality verifies the
support rule. Lemma~\ref{iteration}(ii) makes $T_0'$
$<j(\beta)$-directed closed. After~\eqref{early} the last factor
$e(B)$ is $<e(\theta)$-directed closed, where
$j(\beta)<j(\rho_k)<e(\theta)$. Hence $T'$ is
$<j(\beta)$-directed closed over $\SSS$.
The source orders have rank below $j(\beta)$, and passing to
their Boolean completions and forming the isomorphism in~\eqref{prod}
requires only finitely many further ranks. All these objects
belong to $V_{j(\rho_k)}$, since $j(\beta)+\omega<j(\rho_k)$.

\begin{lem}\label{lift}
Let $G$ be a generic filter for the forcing $\QQ'$ through a
block $i\ge1$ of Section~\ref{step}. Put $U=V[G]$ and let
$e=j(k)$ be as in \eqref{second}. In $U$ there is a $<\lambda$-closed
order $R$ with a greatest element which forces that there are
an $e(\QQ')$-generic filter $H^*$ over $V_{j(\sigma_k)}$ containing
$e\im G$ and an elementary embedding
\[
       e^*: V_{j(\rho_k)}[G]\longrightarrow V_{j(\sigma_k)}[H^*]
\]
extending $e$.
\end{lem}
\begin{proof}
Let $H$ be the $\SSS$-generic inside $U$ and write $U^-=V[H]$
and $U=U^-[G_M]$, where $G_M$ is the given $M$-generic.
Over $U^-$, force with $T_0'$. The embedding
$e$ lifts through the source $\PP(\theta)$ into the target
in~\eqref{early}, since $e(p)=p$ for every
$p\in\PP(\theta)\subseteq V_\theta$. The last coordinate of $H$
is the source $B$-generic. Let $D$ be a directed base for that generic
as in Section~\ref{transfersec}, with $|D|\le\lambda'$.
The restriction of the target generic in~\eqref{early} to
$\SSS$ is $H$. By the rank bound in Section~\ref{transfersec}, the
restriction of $e$ to the chosen set of term names belongs to the
target rank. Evaluating the image names for the members of $D$
in the target generic gives the image $D^*$ of the directed base, with
\[
 |D^*|\le |D|\le\lambda'<j(\beta)<j(\rho_k)<e(\theta).
\]
The $<e(\theta)$-directed closure of $e(B)$ gives a master condition.
By the maximum principle choose a name $\dot m$ in $U^-$ with
\[
 1_{T_0'}\Vdash\dot m\in e(B)\ \land\
 (\forall d\in\dot D^*)\ \dot m\le_{e(B)}d ,
\]
where $\dot D^*$ names the image of the base. Put
$p_*=(1_{T_0'},\dot m)\in T'$. A $T'$-generic over $U^-$ through
$p_*$ therefore contains the image of every condition of the
source $B$-generic in its last factor. Together with $H$ this
gives a lift through $\SSS$.

We factor the image collapse so that the target generic restricts to
$G_M$ on $M$. The auxiliary order $R$ supplies the generics for $T'$
and for the complementary factor of the collapse.

Since $\lambda<\theta=\crit(e)$, we have $e(\lambda)=\lambda$.
Let $H_{T'}$ be $T'$-generic over $U^-$. The closure of $T'$
gives
\[
 ({}^\xi(e(\theta)\times\lambda\times e(\theta)))^{U^-[H_{T'}]}
 =({}^\xi(e(\theta)\times\lambda\times e(\theta)))^{U^-}
 \qquad(\xi<\lambda<j(\beta)).
\]
Enumerating the graphs of conditions by such sequences yields
\[
 \C(\lambda,e(\theta))^{U^-[H_{T'}]}
   =\C(\lambda,e(\theta))^{U^-}.
\]
In $U^-$, restriction to $\theta\times\lambda$ gives a
condition of $M$. Write $M'$ for the conditions whose domains
are contained in $(e(\theta)\setminus\theta)\times\lambda$.
For $(p,p')\in M\times M'$,
\[
 \operatorname{dom}(p)\cap\operatorname{dom}(p')=\varnothing,
 \qquad
 |\operatorname{dom}(p\cup p')|
 \le 2\cdot\max\{|\operatorname{dom}(p)|,|\operatorname{dom}(p')|\}
 <\lambda.
\]
Thus $p\cup p'$ is a condition, with
\[
 (p\cup p')\res(\theta\times\lambda)=p,\qquad
 (p\cup p')\res((e(\theta)\setminus\theta)\times\lambda)=p'.
\]
This gives the order isomorphism with $M\times M'$.
By~\eqref{late} we therefore have
\begin{equation}\label{image}
 e(\QQ')\simeq\SSS*T'*\C(\lambda,e(\theta))
         \simeq\SSS*\big(T'\times M\times M'\big).
\end{equation}
When $p_*\in H_{T'}$, write $e_H$ for the lift through $\SSS$.
For a condition $p\in M$ in its source, fix an enumeration $\langle t_\xi:\xi<\zeta\rangle$
of its graph with $\zeta<\lambda$. The entries of each tuple $t_\xi$
are below $\theta$, so
\[
 e_H(p)=\{e_H(t_\xi):\xi<e_H(\zeta)\}
       =\{t_\xi:\xi<\zeta\}=p.
\]
Thus the projection to $M$ in \eqref{image} can use the given
source $M$-generic.

The remaining forcing needed to complete the lift over $U$ is
\[
                R=\big((T'\mathbin{\downarrow}p_*)
                              \times M'\big)^{U^-}.
\]
In $U^-$ the first factor is $<j(\beta)$-directed closed.
For a decreasing sequence $\langle p_\xi:\xi<\zeta\rangle$ in
$M'$ with $\zeta<\lambda$, the order is reverse inclusion. Hence
$p_\xi\subseteq p_\eta$ for $\xi\le\eta<\zeta$ and the union is a
function. Regularity gives
\[
 \left|\operatorname{dom}\!\left(\bigcup_{\xi<\zeta}p_\xi\right)\right|
 \le |\zeta|\cdot\sup_{\xi<\zeta}|\operatorname{dom}(p_\xi)|
 <\lambda.
\]
The union is a lower bound in $M'$. Since $\lambda<j(\beta)$,
$R$ is $<\lambda$-closed in $U^-$ and has greatest condition
$(p_*,\varnothing)$. The $<\lambda$-closure of $M$ gives
\[
 ({}^\xi R)^{U^-}=({}^\xi R)^U \qquad(\xi<\lambda).
\]
Thus every decreasing sequence of length less than $\lambda$
in $U$ still has its lower bound in $R$.

Let $G_R$ be $R$-generic over $U$.
By the product lemma, $G_M\times G_R$ is generic over $U^-$ for
$M\times((T'\mathbin{\downarrow}p_*)\times M')$. Thus the target
filter contains the required master condition and has the given
restriction to $M$. The image under $e$ of the equivalence
$\QQ'\simeq\SSS*M$ transports the filter to $e(\QQ')$.
Let $\pi$ denote the isomorphism of Boolean completions
from~\eqref{prod} and write $\widehat G$ for
the ultrafilter induced by the source generic $G$. Then
$\pi[\widehat G]=\widehat{H*G_M}$. Let $\mathcal U$ be the target
ultrafilter on the completion of $e(\SSS)*e(M)$. For each
$b\in\widehat G$ choose $g\in H*G_M$ whose Boolean value
$\|g\|$ satisfies $\|g\|\le\pi(b)$. The two lifts put
$\|e(g)\|$ in $\mathcal U$, and
\[
 \|e(g)\|=e(\|g\|)\le e(\pi(b))=e(\pi)(e(b)).
\]
It follows that $e\im\widehat G\subseteq e(\pi)^{-1}[\mathcal U]$.
The induced filter $H^*$ on $e(\QQ')$ therefore satisfies
$e\im G\subseteq H^*$. The lifting criterion gives the
required lift in the $R$-extension.
\end{proof}

\begin{prop}\label{localfamilies}
Let $U$ be any extension by the forcing $\QQ'$ through a block
$i\ge1$ of Section~\ref{step}. In $U$ a single pair $(R,\FF)$
satisfies $\mathsf S_\varepsilon(\theta,\Delta)$ for every infinite
cardinal $\varepsilon<\lambda$. For each $p\in R$, every subfamily of
$\FF(p)$ of size less than $\theta$ has nonempty intersection.
\end{prop}
\begin{proof}
Put $X=[\Delta]^{<\theta}$ in $U$. The map
$\xi\mapsto\{\xi\}$ for $\xi<\Delta$ gives the lower bound. Since
$|x|<\theta\le\delta$ for $x\in X$, every nonempty $x\in X$
is the range of a function $\delta\to\Delta$. Thus
\[
 \Delta\le |X|\le 1+\Delta^\delta
 =\Delta^\delta=(2^\delta)^\delta
 =2^{\delta\cdot\delta}=2^\delta=\Delta.
\]
Fix a bijection $b:\Delta\to X$ in $U$. The relation
\[
 \{(\zeta,\gamma)\in\Delta\times\Delta:\gamma\in b(\zeta)\}
\]
codes $b$, since each value is the corresponding section of the
relation. For $\xi<\theta$, a sequence
$\langle C_\alpha:\alpha<\xi\rangle$ of subsets of $X$ has code
\[
 E=\{(\zeta,\alpha)\in\Delta\times\xi:b(\zeta)\in C_\alpha\},
 \qquad C_\alpha=\{b(\zeta):(\zeta,\alpha)\in E\}.
\]
The name for $b$ and names for these codes can be taken in
$V_{j(\rho_k)}$, by the inaccessible rank calculation in
Lemma~\ref{cardinals}, since $\QQ'\in V_{j(\rho_k)}$ and
$\theta\le\Delta<j(\rho_k)$. Thus $X=\operatorname{ran}(b)$,
its subsets and the sequences belong to the source rank
extension of~\eqref{second}.
Take $R$ from Lemma~\ref{lift}. Fix an $R$-name $\dot e^*$ for
the lift. In forcing formulas we omit checks on ground parameters
when their meaning is clear. Put $s=e\im\Delta$. Then
$\rk(s)\le e(\Delta)<j(\sigma_k)$, so $s\in V_{j(\sigma_k)}$.
In the target extension $s$ still has order type $\Delta$, so
\[
 |s|=|\operatorname{otp}(s)|=|\Delta|
 \le\Delta<\lambda'<j(\beta)<j(\rho_k)<e(\theta).
\]
Since $s\subseteq e(\Delta)$, this proves
\[
             1_R\Vdash s\in\dot e^*(X).
\]
In $U$ define
\[
 \FF(p)=\{C\subseteq X:p\Vdash_{R}
                  \check s\in\dot e^*(\check C)\}.
\]
\begin{enumerate}
\item If $q\le p$, then $p\Vdash_R s\in\dot e^*(C)$ implies
$q\Vdash_R s\in\dot e^*(C)$, so $\FF(p)\subseteq\FF(q)$.
For $\xi<\Delta$, elementarity gives
\[
 1_R\Vdash
 s\in\{y\in\dot e^*(X):e(\xi)\in y\}
    =\dot e^*(\{x\in X:\xi\in x\}).
\]
Here we use $e(\xi)\in s$. Thus $\{x\in X:\xi\in x\}\in\FF(p)$.
\item Let $\langle C_\alpha:\alpha<\varepsilon_0\rangle$ be a partition of
$X$ with $\varepsilon_0<\theta$. The lift fixes $\varepsilon_0$ and all its
elements, so
\[
 1_R\Vdash s\in\dot e^*(X)
 =\bigcup_{\alpha<\varepsilon_0}\dot e^*(C_\alpha).
\]
Choose $q\le p$ and $\alpha<\varepsilon_0$ with
$q\Vdash_R s\in\dot e^*(C_\alpha)$. Then $C_\alpha\in\FF(q)$.
\item Suppose $C_\xi\in\FF(p)$ for $\xi<\varepsilon_1<\theta$.
If $\varepsilon_1=0$, the intersection is $X$, which contains
$\varnothing$. Otherwise the sequence belongs to the source of
the lift. Since the lift fixes $\varepsilon_1$ pointwise, $p$ forces
\[
 s\in\bigcap_{\xi<\varepsilon_1}\dot e^*(C_\xi)
     =\dot e^*\Bigl(\bigcap_{\xi<\varepsilon_1}C_\xi\Bigr).
\]
If the intersection were empty in $U$, then elementarity
would give $\dot e^*(\bigcap_{\xi<\varepsilon_1}C_\xi)=\varnothing$,
contrary to the forced membership.
\end{enumerate}
For a decreasing sequence of length $\zeta\le\varepsilon<\lambda$,
the $<\lambda$-closure of $R$ gives the required lower bound.
\end{proof}

The maximum principle gives names for these pairs in $V$.
In the block extension
\[
 |\fin\delta\times\theta|=\delta\cdot\theta=\delta<\lambda',
 \qquad |\Delta\times\theta|=\Delta\cdot\theta=\Delta<\lambda'.
\]
Let $U'$ be an extension of $U$ by a subsequent $<\lambda'$-closed
tail. The displayed cardinal bounds and closure give
\begin{align*}
 \pow(\fin\delta\times\theta)^{U'}&=\pow(\fin\delta\times\theta)^U,\\
 \pow(\Delta\times\theta)^{U'}&=\pow(\Delta\times\theta)^U,\\
 ({}^\xi R)^{U'}&=({}^\xi R)^U\qquad(\xi<\lambda).
\end{align*}
The first equality preserves the collection of colorings.
For each $\xi<\theta<\lambda'$, the tail adds no functions
$\xi\to\Delta$. In particular $([\Delta]^{<\theta})^{U'}=X$,
so $b$ is still a bijection onto $X$. By the second equality
every code $E$ for a partition or a sequence of fewer than
$\theta$ subsets of $X$ is already in $U$. The last equality
preserves the closure of $R$. These facts give
Propositions~\ref{transfer} and~\ref{localfamilies} in $U'$
with the same pair $(R,\FF)$.

\section{Limit stages and the final collapse}\label{limits}

For a limit ordinal $0<\iota<\Omega$, let $\QQ^{<\iota}$
be the full-support iteration of the preceding stages and put
\[
                        \Lambda=\sup_{i<\iota}\lambda_i .
\]

Let $\QQ_{\le i}$ be the initial segment through block $i$. By
Lemma~\ref{iteration}(iii), the full support of the outer iteration
gives
\[
 \QQ^{<\iota}\simeq \QQ_{\le i}*\dot R_{i,\iota}\qquad(i<\iota),
\]
where the internal Easton supports of the factors of the tail remain
in force. Each later factor is forced to be $<\lambda_i$-directed
closed. The full support of the outer tail allows any union of its
supports, so by Lemma~\ref{iteration}(ii),
\[
 1_{\QQ_{\le i}}\Vdash
    \dot R_{i,\iota}\text{ is }<\check\lambda_i\text{-directed closed}.
\]
The same argument at the preparation gives $<\kappa$-directed closure.

Let $U$ be the $\QQ^{<\iota}$-extension and let $U_i$ be its
$\QQ_{\le i}$-extension. For each $\kappa\le\eta<\Lambda$, choose $i<\iota$
with $\eta<\lambda_i$. The closure and $\eta<\lambda_i$ give
\[
 \pow(\eta)^U=\pow(\eta)^{U_i},\qquad
 {}^\xi\eta\cap U={}^\xi\eta\cap U_i\quad(\xi\le\eta).
\]
The function equality preserves whether $\eta$ is a cardinal and, if
so, its cofinality. The same closure preserves $(\eta^+)^{U_i}$:
it preserves all cardinals below $\lambda_i$ and the regular cardinal
$\lambda_i$, and $(\eta^+)^{U_i}\le\lambda_i$ for a cardinal $\eta<\lambda_i$.
Thus the union of the lists enumerates the cardinals in
\[
 [\kappa,\Lambda)=\bigcup_{i<\iota}[\kappa,\lambda_i].
\]
If $|\Lambda|^U<\Lambda$, then some $i<\iota$ satisfies
$|\Lambda|^U<\lambda_i\le\Lambda$, contradicting
$\lambda_i=|\lambda_i|^U\le|\Lambda|^U$. Thus $\Lambda$ is a cardinal.
For each cardinal $\eta$ in this interval,
\[
 (2^\eta)^U\le(2^\eta)^{U_i}=(\eta^+)^{U_i}=(\eta^+)^U
 \le(2^\eta)^U .
\]
For an earlier singular $\eta$, the closure also gives
\[
 \pow([\eta]^{<\omega}\times\eta)^U
 =\pow([\eta]^{<\omega}\times\eta)^{U_i},
 \qquad |[\eta]^{<\omega}\times\eta|^{U_i}=\eta<\lambda_i.
\]
Together with preservation of cardinalities at most $\eta$, this
preserves its earlier uniform bound.

\smallskip
\noindent\emph{The bound at $\Lambda$.}

Suppose that $\Lambda$ is singular. In the extension by the initial segment put
$\varepsilon=\cf(\Lambda)$ and fix a cofinal sequence
$\langle b_\alpha:\alpha<\varepsilon\rangle$ in $\Lambda$.
We have $\cf(\iota)=\varepsilon$: a cofinal sequence in $\iota$
gives one in $\Lambda$ by $i\mapsto\lambda_i$, and any sequence
of $<\varepsilon$ indices is bounded in $\iota$ since
\[
 A\subseteq\iota,\quad |A|<\varepsilon
 \ \Longrightarrow\ 
 \sup_{i\in A}\lambda_i<\Lambda
 \ \Longrightarrow\ \sup A<\iota .
\]
The sequence $\langle\lambda_i^-:0<i<\iota\rangle$ is cofinal in
$\Lambda$, since $\lambda_h\le\lambda_{h+1}^-$ for every $h<\iota$.
Choose the indices recursively so that
\[
 0<i_\alpha<\iota,\qquad
 \sup_{\xi<\alpha}(i_\xi+1)\le i_\alpha,\qquad
 \max\{b_\alpha,\mu,\varepsilon\}<\lambda_{i_\alpha}^- .
\]
The first two conditions leave a tail of $\iota$ available, and
cofinality of the $\lambda_i^-$ gives the third. In particular,
$\sup_{\alpha<\varepsilon}i_\alpha=\iota$.

The families from the individual blocks
persist in this extension by the initial segment. For each $\alpha<\varepsilon$,
the parameters satisfy
\begin{align*}
 \sup_{\xi<\alpha}2^{\Delta_{i_\xi}}
 &=\sup_{\xi<\alpha}\lambda_{i_\xi}
 \le \lambda_{i_\alpha}^-<\theta_{i_\alpha},\\
 \max\{\mu,\varepsilon\}&<\lambda_{i_\alpha}^-
 <\theta_{i_\alpha}\le\delta_{i_\alpha}
 <\Delta_{i_\alpha}<\lambda_{i_\alpha}<\Lambda .
\end{align*}

Section~\ref{step} gives
\[
 \sup_{\alpha<\varepsilon}\upsilon_{i_\alpha}
 =\sup_{i<\iota}\lambda_i=\Lambda .
\]
By Propositions~\ref{transfer} and~\ref{localfamilies}, we have
$(\delta_{i_\alpha},\theta_{i_\alpha})\tr(\upsilon_{i_\alpha},\mu)$
and a pair satisfying
$\mathsf S_\varepsilon(\theta_{i_\alpha},\Delta_{i_\alpha})$.
Lemma~\ref{selection} with $\tau=\mu$ now gives
\[
                         \UB(\Lambda,\max\{\mu,\varepsilon\}).
\]
\smallskip
\noindent\emph{Continuing the iteration.}
All stage expressions belong to the ground model, so
$\QQ^{<\iota}$ is weakly homogeneous by
Lemma~\ref{iteration}(i). Since $\Lambda$ is a ground ordinal, there
is a ground ordinal $\Lambda^{(1)}$ such that
\[
                 1_{\QQ^{<\iota}}\Vdash (\check \Lambda)^+=\check {\Lambda^{(1)}} .
\]

Indeed, let $p,q$ force that $(\check\Lambda)^+$ equals
$\check\alpha,\check\beta$, respectively. Choose an automorphism $\pi$
and $r\le\pi(p),q$ by weak homogeneity. Then
\[
 r\Vdash (\check\Lambda)^+=\check\alpha
 \quad\text{and}\quad r\Vdash(\check\Lambda)^+=\check\beta ,
\]
so $\alpha=\beta$. A ground-model cofinal map of smaller length
would remain cofinal in the extension, so
\[
 \Lambda^{(1)}
  =\cf^{U}(\Lambda^{(1)})\le\cf^V(\Lambda^{(1)})\le\Lambda^{(1)} .
\]
Since the initial segment belongs to $V_\Omega$, its size is $<\Omega$.
Thus it preserves the inaccessibility of $\Omega$ and
$\Lambda^{(1)}=(\Lambda^+)^U<\Omega$.

By \eqref{height} we can take ground inaccessibles satisfying
\[
 \max\{\Lambda^{(1)},\rk(\QQ^{<\iota}),|\QQ^{<\iota}|\}
 <\Lambda^{(2)}<\Lambda^{(3)}<\Omega.
\]
Append the two collapses
\[
 M_1=\C(\Lambda^{(1)},\Lambda^{(2)}),\qquad
 M_2=\C(\Lambda^{(2)},\Lambda^{(3)}).
\]
Let $U_0$ be the extension by the initial segment and let $U_1,U_2$ be its successive
extensions by $M_1,M_2$. The composition $M_1*M_2$ is
$<\Lambda^{(1)}$-directed closed. Since $\Lambda<\Lambda^{(1)}$, we have
\[
 \pow(\Lambda)^{U_0}=\pow(\Lambda)^{U_2},
 \qquad \cf^{U_0}(\Lambda)=\cf^{U_2}(\Lambda).
\]

The same closure preserves the subsets of
$[\Lambda]^{<\omega}\times\Lambda$, a set of size $\Lambda$ in $U_0$,
and the cardinalities at most $\Lambda$. In particular,
$\UB(\Lambda,\max\{\mu,\varepsilon\})$ persists when $\Lambda$ is singular.

In $U_0$ the cardinal $\Lambda^{(2)}$ is inaccessible. Let
$\beta=(2^\Lambda)^{U_0}$ and fix a bijection
$e:\beta\to\pow(\Lambda)^{U_0}$ in $U_0$. In $U_1$ the first
collapse gives
\[
 \Lambda^{(1)}\le\beta<\Lambda^{(2)},\qquad
 |\beta|^{U_1}=\Lambda^{(1)},\qquad
 \pow(\Lambda)^{U_1}=\pow(\Lambda)^{U_0}=e\im\beta.
\]
Hence $(2^\Lambda)^{U_1}=|\beta|^{U_1}=\Lambda^{(1)}$.

For $r=1,2$, the next endpoint $\Lambda^{(r+1)}$ is inaccessible
in $U_{r-1}$. By Definition~\ref{collapse} and the subsequent
chain condition calculation, $M_r$ has size $\Lambda^{(r+1)}$
and is $\Lambda^{(r+1)}$-cc there. A nice $M_r$-name for a subset
of $\Lambda^{(r)}$ is coded by $\Lambda^{(r)}$ antichains of size
$<\Lambda^{(r+1)}$. In $U_{r-1}$ the number of codes is at most
\[
 \bigl((\Lambda^{(r+1)})^{<\Lambda^{(r+1)}}\bigr)^{\Lambda^{(r)}}
 =(\Lambda^{(r+1)})^{\Lambda^{(r)}}=\Lambda^{(r+1)}.
\]
In $U_r$ the collapse and Cantor's theorem give
\[
 \Lambda^{(r+1)}=(\Lambda^{(r)})^+
 \le 2^{\Lambda^{(r)}}\le\Lambda^{(r+1)}.
\]

The second collapse is $<\Lambda^{(2)}$-directed closed. Since
$\Lambda<\Lambda^{(1)}<\Lambda^{(2)}$,
\[
 \pow(\Lambda)^{U_2}=\pow(\Lambda)^{U_1},
 \qquad
 \pow(\Lambda^{(1)})^{U_2}=\pow(\Lambda^{(1)})^{U_1}.
\]
It preserves $\Lambda^{(1)},\Lambda^{(2)}$, so the three equalities
hold together in $U_2$:
\[
 2^\Lambda=\Lambda^{(1)},\qquad
 2^{\Lambda^{(1)}}=\Lambda^{(2)},\qquad
 2^{\Lambda^{(2)}}=\Lambda^{(3)}.
\]
The four new list entries satisfy
\[
 \Lambda^{(r+1)}=(\Lambda^{(r)})^+
 \quad(0\le r<3),\qquad \Lambda^{(0)}=\Lambda .
\]
In particular the three new successors are regular.
Write $D_0=\QQ^{<\iota}$ and let $\dot e_r$ name an enumeration
of $M_r$ by $\Lambda^{(r+1)}$ over the preceding initial segment. Deciding
the index of a condition in this enumeration and then strengthening
into $D_{r-1}$ gives the dense set
\[
 D_r=\{(p,\dot e_r(\xi)):p\in D_{r-1},\
                 \xi<\Lambda^{(r+1)}\}\qquad(r=1,2).
\]
In $V$ their sizes satisfy
\[
 |D_1|\le|\QQ^{<\iota}|\cdot\Lambda^{(2)}=\Lambda^{(2)},
 \qquad
 |D_2|\le|D_1|\cdot\Lambda^{(3)}\le\Lambda^{(3)}.
\]
Since $|\QQ^{<\iota}|<\Lambda^{(2)}<\Lambda^{(3)}$ and both factors
are forced to be $\Lambda^{(3)}$-cc, the resulting iteration is
$\Lambda^{(3)}$-cc. This initial segment satisfies the four induction
assertions of Section~\ref{step}. Block $\iota$ starts with
$\lambda_\iota^-=\Lambda^{(3)}$ and $\upsilon_\iota=\Lambda^{(1)}$.

At $\Omega$ take the full-support limit and omit the two
collapses used at proper limits. Given $\xi<\Omega$, choose a
completed block $i$ with $\xi<\lambda_i$. Write $U_i$ for the
extension by the initial segment and $U_*$ for the extension up to height $\Omega$.

The initial segment has size $<\Omega$, so $\Omega$ is inaccessible in $U_i$.
The remaining tail is $<\lambda_i$-closed. Since $\xi<\lambda_i$,
\[
 \pow(\xi)^{U_*}=\pow(\xi)^{U_i},\qquad
 |\pow(\xi)|^{U_*}\le|\pow(\xi)|^{U_i}<\Omega,\qquad
 {}^\xi\Omega\cap U_*={}^\xi\Omega\cap U_i.
\]
In particular, every $f:\xi\to\Omega$ in $U_*$ satisfies
$\sup f\im\xi<\Omega$, by regularity in $U_i$. This holds for
all $\xi<\Omega$, so $\cf^{U_*}(\Omega)=\Omega$. Together with the
power set bound this proves that $\Omega$ remains inaccessible.
For a cardinal $\eta\in[\kappa,\Omega)$, choose $i$ with
$\eta<\lambda_i$. The tail preserves $(\eta^+)^{U_i}\le\lambda_i$
and the subsets of $\eta$. Hence
\[
 (2^\eta)^{U_*}=(2^\eta)^{U_i}=(\eta^+)^{U_i}=(\eta^+)^{U_*}.
\]
If $\eta$ is a singular list entry with uniform bound $\nu$, then
$\mu<\eta$ since the first two entries $\kappa,\mu$ are regular.
In $U_*$, for any cardinal $\xi<\eta$,
\[
 2^\xi\le 2^{\max\{\kappa,\xi\}}=(\max\{\kappa,\xi\})^+<\eta,
\]
since $\eta$ is a limit cardinal and $\GCH$ holds at
$\max\{\kappa,\xi\}$. Thus $\eta$ is a strong limit in $U_*$.
Put $\nu'=\max\{\nu,\mu\}$. We have
\[
 \mu\le\nu'<\eta,\qquad
 \UB(\eta,\nu)\ \Longrightarrow\ \UB(\eta,\nu').
\]

Collapse $\mu$ to $\omega$ by $P_{\mathrm f}$, the order of finite
partial functions from $\omega$ to $\mu$ with extension as
strengthening. For $\xi<\omega$ and $\gamma<\mu$, the sets of
conditions containing $\xi$ in their domain, or $\gamma$ in their
range, are dense. Given $p$, the extensions
\[
 p\cup\{(\xi,0)\}\quad(\xi\notin\operatorname{dom}(p)),
 \qquad
 p\cup\{(n,\gamma)\}\quad(n\in\omega\setminus\operatorname{dom}(p))
\]
witness this. For the resulting extension $W=U_*[G_{\mathrm f}]$,
\[
 \bigcup G_{\mathrm f}:\omega\twoheadrightarrow\mu,\qquad
 \mu\le |P_{\mathrm f}|^{U_*}
 \le\omega\cdot\sup_{n<\omega}(\omega\cdot\mu)^n=\mu .
\]
The lower bound comes from $\gamma\mapsto\{(0,\gamma)\}$, and the
upper bound counts finite graphs. Thus $P_{\mathrm f}$ is
$(\mu^+)^{U_*}$-cc and preserves cardinals and regularity from
$(\mu^+)^{U_*}$ upward. For $\xi<(\mu^+)^{U_*}$ the old
bound $|\xi|^{U_*}\le\mu$ gives $|\xi|^W\le|\mu|^W=\aleph_0^W$.
Since $(\mu^+)^{U_*}$ remains uncountable,
\[
 \aleph_1^W=(\mu^+)^{U_*}.
\]
For an infinite ordinal $\eta$, a nice name for a subset of $\eta$
is coded by a function $\eta\to\pow(P_{\mathrm f})$. The number
of these codes in $U_*$ is bounded by
\[
 |\pow(P_{\mathrm f})|^\eta=(2^\mu)^\eta=2^{\mu\cdot\eta}.
\]
For reals and for cardinals $\eta\ge(\mu^+)^{U_*}$ below $\Omega$,
respectively, this yields in $W$
\begin{align*}
 \aleph_1 &\le 2^\omega\le (2^{\mu\cdot\omega})^{U_*}
                 =(\mu^+)^{U_*}=\aleph_1,\\
 \eta^+ &\le 2^\eta\le (2^{\mu\cdot\eta})^{U_*}
                 =(\eta^+)^{U_*}=\eta^+ .
\end{align*}
These calculations give $\GCH$ below $\Omega$. They also give
$(2^\eta)^W<\Omega$ for each cardinal $\eta<\Omega$, and
$\cf^W(\Omega)=\Omega$ by the chain condition, so $\Omega$ stays
inaccessible.

Every singular cardinal $\eta$ of $W$ below $\Omega$ lies above $\mu$
and was singular in $U_*$, since an old regular cardinal at least
$(\mu^+)^{U_*}$ stays regular. For the bound $\nu'$ chosen above,
$|P_{\mathrm f}|^{U_*}=\mu\le\nu'<\eta$. Lemma~\ref{preserve} gives
\[
 \UB(\eta,|\nu'|^W),\qquad
 |\nu'|^W\le\nu'<\eta .
\]
Since $\eta$ is a limit cardinal, $(|\nu'|^W)^+<\eta$, and hence
$\eta$ is \J{}. These conclusions are absolute to $V_\Omega^W$:
subsets and the graphs that code colorings, cofinal maps and
cardinality comparisons at $\eta$ lie in $V_{\eta+\omega}^W$
for each infinite cardinal $\eta<\Omega$.

To locate the two Rowbottom cardinals, for each nonzero limit
$\iota$ put $\Lambda_\iota=\sup_{i<\iota}\lambda_i$ and let $L_\iota$ be the order
type of the union of the lists before inserting $\Lambda_\iota$.
We compute the list lengths in $V$.

\smallskip
\noindent\emph{Lengths through stage $\kappa$.}

Let $\ell_i$ denote the length after block $i$. A block with
incoming length $\alpha<\kappa$ has outgoing length
$\alpha+j_i(\alpha)=\alpha+\alpha=\alpha\cdot2$.
The finite recurrence and its limit are
\[
 \ell_0=3\cdot2,\qquad
 \ell_{n+1}=\ell_n\cdot2=3\cdot2^{n+2}\quad(n<\omega),
 \qquad
 L_\omega=\sup_{n<\omega}\ell_n=\sup_{n<\omega}3\cdot2^{n+1}=\omega .
\]
For $i<\kappa$, induction gives $\ell_i<\kappa$. The initial
length is $3<\kappa$. At a successor step the bound follows from
$|\alpha\cdot2|=|\alpha|\cdot2<\kappa$. At a nonzero limit
$\iota<\kappa$, regularity gives
\[
 L_\iota=\sup_{i<\iota}\ell_i<\kappa,\qquad
 |L_\iota+4|\le|L_\iota|+4<\kappa,\qquad L_\iota+4<\kappa .
\]
Thus the incoming length $L_\iota+4$ satisfies the same bound.
Since the lengths are strictly increasing, $i\le\ell_i$ and
\[
 \kappa=\sup_{i<\kappa}i\le L_\kappa
 =\sup_{i<\kappa}\ell_i\le\kappa .
\]

\smallskip
\noindent\emph{The first fixed point.}
Put $\iota_0=\kappa+\omega$. Before the insertion of
$\Lambda_{\iota_0}$, every list $\Gamma$ satisfies $\xi<\Gamma(\xi)$ for
all positions $\xi$. 
For the initial list,
\[
 0<\kappa=\Gamma(0),\qquad 1<\mu=\Gamma(1),
 \qquad 2<\lambda_*=\Gamma(2).
\]
At a limit $\iota\le\kappa$ the four insertions preserve the inequality:
\[
 |L_\iota+r|\le\kappa<\Lambda_\iota
 \ \Longrightarrow\ L_\iota+r<\Lambda_\iota\le\Gamma(L_\iota+r)
 \qquad(0\le r\le3).
\]

At a block, apply
elementarity to the
whole assertion for $\Gamma$. For every $\xi$ in the domain of $j(\Gamma)$
we have $\xi<j(\Gamma)(\xi)$. The old length $\alpha$ is below
$\theta=j(\kappa)$ by the choice of $\beta$. For
$\eta=j(\Gamma)(\xi)$, we have $\alpha<\theta\le\eta$ and $\xi<\eta$.
Since $\eta$ is an infinite cardinal in $V$,
\[
 |\alpha+\xi|\le |\alpha|+|\xi|<\eta,
 \qquad \alpha+\xi<\eta=(\Gamma{}^\frown j(\Gamma))(\alpha+\xi).
\]

For $n<\omega$, let $\alpha$ be the incoming length of block $\kappa+n$.
Since $L_\kappa=\kappa\le\alpha$,
\[
 \theta_{\kappa+n}=j_{\kappa+n}(\kappa)
 \le j_{\kappa+n}(\alpha)
 \le\alpha+j_{\kappa+n}(\alpha)=\ell_{\kappa+n}\le L_{\iota_0}.
\]

For these blocks $\lambda_{\kappa+n}=\lambda_{\kappa+n+1}^-$, and so
\[
 \theta_{\kappa+n}\le\lambda_{\kappa+n}
 =\lambda_{\kappa+n+1}^-<\theta_{\kappa+n+1}.
\]

The union of the lists is a strictly increasing map from $L_{\iota_0}$
into $\Lambda_{\iota_0}$, so
\[
 \Lambda_{\iota_0}=\sup_{n<\omega}\lambda_{\kappa+n}
 =\sup_{n<\omega}\theta_{\kappa+n}
 \le L_{\iota_0}\le\Lambda_{\iota_0}.
\]
Thus $\Gamma(L_{\iota_0})=\Lambda_{\iota_0}=L_{\iota_0}$ at the
insertion, whereas $\xi<\Gamma(\xi)$ for $\xi<L_{\iota_0}$.

At each of the stages $\iota\in\{\omega,\iota_0\}$, the tops of
the preceding $\omega$ blocks form a strictly increasing cofinal
sequence in $\Lambda_\iota$. In the corresponding extension by the initial segment,
\[
 \omega\le\cf(\Lambda_\iota)\le\omega<\mu<\Lambda_\iota,
 \qquad \max\{\mu,\cf(\Lambda_\iota)\}=\mu.
\]
Thus $\UB(\Lambda_\iota,\mu)$ holds at both limits and persists
up to the final collapse.

\smallskip
\noindent\emph{After the collapse.}

Let $\Gamma$ be the enumeration before the collapse, with
$\Gamma(0)=\kappa$ and $\Gamma(1)=\mu$. Let $\Gamma_W$ enumerate
the infinite cardinals of $W$ below $\Omega$. The collapse replaces
the first two entries by $\omega$ and leaves the subsequent
cardinals and their order unchanged. Thus
\[
 \Gamma_W(0)=\omega,\qquad
 \Gamma_W(1+\xi)=\Gamma(2+\xi)\quad(\xi<\Omega).
\]
For $0<\zeta<\Omega$, write $\zeta=1+\xi$, so $2+\xi=1+\zeta$.
Since $\Gamma_W(\zeta)=\aleph_\zeta$, this gives
$\aleph_\zeta=\Gamma(1+\zeta)$ for every $0<\zeta<\Omega$.
Using $1+\zeta=\zeta$ for every infinite $\zeta$, we get in $W$
\begin{align*}
 \aleph_\omega&=\Gamma(1+\omega)=\Gamma(L_\omega)=\Lambda_\omega,\\
 \aleph_{\Lambda_{\iota_0}}
 &=\Gamma(1+\Lambda_{\iota_0})=\Gamma(L_{\iota_0})=\Lambda_{\iota_0},\\
 \omega\le\xi<\Lambda_{\iota_0}
 &\ \Longrightarrow\ \xi<\Gamma(\xi)=\aleph_\xi .
\end{align*}
The finite indices also satisfy $n<\aleph_n$, so $F(0)=\Lambda_{\iota_0}$.
At each of the two limits the bound $\mu$ had persisted to $U_*$.
By Lemma~\ref{preserve},
\[
 U_*\models\UB(\Lambda_\iota,\mu)
 \ \Longrightarrow\ W\models\UB(\Lambda_\iota,\aleph_0)
 \qquad(\iota\in\{\omega,\iota_0\}),
\]
where the equality uses $|\mu|^W=\aleph_0$. Thus both cardinals
are Rowbottom.

Since $\Omega$ remains inaccessible in $W$, there is a least
inaccessible $\chi$ in $W$. Put $\alpha_0=0$ and
$\alpha_{n+1}=\aleph_{\alpha_n}$ for $n<\omega$. For $\xi<\chi$, induction using regularity of $\chi$ at limit
indices gives
\begin{align*}
 \aleph_0&<\chi,\\
 \aleph_\xi<\chi&\ \Longrightarrow\ \aleph_{\xi+1}=(\aleph_\xi)^+<\chi,\\
 \aleph_\xi&=\sup_{\zeta<\xi}\aleph_\zeta<\chi
       \qquad(\xi\text{ a nonzero limit}).
\end{align*}
Thus $\aleph_n<\chi$ and $\alpha_{n+1}=\aleph_{\alpha_n}<\chi$
whenever $\alpha_n<\chi$.
By $\cf(\chi)>\omega$,
\[
 \aleph_\omega=\sup_{n<\omega}\aleph_n<\chi,\qquad
 F(0)=\sup_{n<\omega}\alpha_n<\chi.
\]
For each cardinal $\eta<\chi$, all subsets of $\eta$ and all
graphs needed for the partition properties or for cardinality
and cofinality comparisons have rank $<\eta+\omega<\chi$.
Thus the preceding assertions about cardinals below $\chi$
are absolute to $V_\chi^W$.

If $\zeta$ were an uncountable regular limit cardinal below $\chi$,
then for every infinite cardinal $\eta<\zeta$,
\[
 2^\eta=\eta^+<\zeta,\qquad \cf(\zeta)=\zeta>\omega .
\]
This would make $\zeta<\chi$ inaccessible. So to exclude all
regular infinite cardinals from the \J{} class it suffices to
consider successors and $\omega$. For every infinite cardinal
$\eta$ with $\eta^+<\chi$, the theorem of Erd\H{o}s, Hajnal
and Rado~\cite[Theorem~2.1]{rinot} gives a coloring
$c:[\eta^+]^2\to\eta^+$ with $c\im[Y]^2=\eta^+$ for every
$Y\in[\eta^+]^{\eta^+}$, using $2^\eta=\eta^+$. Let
$\bar c:\fin{\eta^+}\to\eta^+$ agree with $c$ on pairs and take
value zero elsewhere. Then
\[
 \eta^+=c\im[Y]^2\subseteq\bar c\im\fin Y\subseteq\eta^+
 \qquad(Y\in[\eta^+]^{\eta^+}),
\]
so $\eta^+$ is not \J{}.

At $\omega$, let $c:\fin\omega\to\omega$ be given by $c(s)=|s|$.
For each infinite $Y\subseteq\omega$ and each $n<\omega$, the
first $n$ members of $Y$ form an $s\in\fin Y$ with $c(s)=n$.
Thus $c\im\fin Y=\omega$.
This proves
the last assertion of Theorem~\ref{main}.

\section{From one extendible to relative consistency}\label{classforcing}
Theorem~\ref{classmain} uses the iteration along the ordinals
of a countable model, in which each bounded part is a set
forcing. Lemma~\ref{preta} establishes pretameness. The preservation
theorem for pretame forcing supplies the axioms other than Power Set;
closure of the quotients supplies Power Set.

Assume that $\ZFC$ with an extendible cardinal is consistent.
By completeness and downward L\"owenheim--Skolem, there is a
countable model $N$ of this theory, with $\kappa$ extendible in $N$.
By Williams \cite[Theorem~1.41]{williams}, $N$ admits an expansion
$(N,\mathcal X)$ to G\"odel--Bernays theory with global choice.
Taking a countable elementary substructure containing all
elements of $N$, we may assume that $(N,\mathcal X)$ is countable.
The membership relation may be externally ill-founded. The recursion
and all set forcing relations are computed within the model.

For each bound $d$ in $N$, choose an inaccessible $\rho>\max\{\kappa,d\}$
and then an extendibility map $v:V_{\rho'}\to V_{\sigma'}$
with $\rho+\omega<\rho'<v(\kappa)$. Restriction gives the witnesses used
in~\eqref{height}:
\[
 v\res V_\rho:V_\rho\longrightarrow V_{v(\rho)},\qquad
 \crit(v\res V_\rho)=\kappa,\qquad
 \max\{\kappa,d\}<\rho<v(\kappa)<v(\rho).
\]
Both heights are inaccessible in $N$: the target sees that
$v(\rho)$ is inaccessible and $v(\rho)+\omega=v(\rho+\omega)<\sigma'$
makes the calculation absolute to $N$. The proof of
Lemma~\ref{anticipate} yields one function that anticipates
each set at arbitrarily high source ranks. For parameters
$\vec u\in V_\kappa$, any witness to $\Phi(\vec u)$ lies in some
$V_{v(\kappa)}$. Since $V_\kappa\prec V_{v(\kappa)}$ and witnesses
are upward absolute, we have, internally to $N$,
\[
 V_\kappa\models\Phi(\vec u)
 \quad\Longleftrightarrow\quad V_\rho\models\Phi(\vec u)
 \quad\Longleftrightarrow\quad V\models\Phi(\vec u)
 \qquad(\rho>\kappa\text{ inaccessible}).
\]
An extendibility map $v:V_\rho\to V_\sigma$ transfers the first
equivalence to
\[
 V_{v(\kappa)}\models\Phi(\vec u)
 \quad\Longleftrightarrow\quad V_\sigma\models\Phi(\vec u)
 \qquad(\vec u\in V_{v(\kappa)}).
\]
This gives the agreement used in defining the anticipating
function. Only $\Phi$ and its relativizations to set ranks are needed.

The recursion of Sections~\ref{step}--\ref{limits} extends along
the ordinals, omitting the final height and the last collapse and
using full supports at set limits. Choices are made by minimizing
rank and then applying global choice. Each stage uses a set of earlier
values and produces a set. Ordinary recursion with class parameters gives a recursion
$s_\alpha$ of length $\alpha$ for each ordinal $\alpha$.
Uniqueness gives $s_\beta\res\alpha=s_\alpha$ for $\alpha\le\beta$,
so the class function given by $s_\alpha(i)$ for any $\alpha>i$
agrees with all the set recursions on their domains.

The proofs through
each set cut are set arguments.
At block $i$ the completed initial segment has regular top $\lambda_i$.
The choice of $\beta$ and \eqref{ranks} give
$i<\beta<j_i(\kappa)\le\lambda_i$, so these tops are unbounded.

The class forcing $\mathbb D$ is the union of the set-length initial segments,
with each condition identified with its extension by trivial terms.
We suppress the trivial coordinates. For initial segments $P$ and $Q$ of lengths $\alpha\le\beta$, respectively,
if $p\in Q$ and $r\le_P p\res P$, then
\[
 q=r\cup(p\res[\alpha,\beta))\in Q,\qquad
 q\le_Q p,\qquad q\res P=r .
\]
This makes the inclusion of initial segments complete. If $P$ is a completed
initial segment with top $\lambda$, the factorization from Section~\ref{step}
gives for each later initial segment
\[
 Q\simeq P*\dot R,\qquad
 1_P\Vdash\dot R\text{ is }<\check\lambda\text{-directed closed}.
\]
The translations commute with extension by trivial terms.

\begin{lem}\label{preta}
Suppose $\langle D_i:i<\varepsilon_{\mathrm d}\rangle$ is a class family of
dense subclasses of $\mathbb D$, with $\varepsilon_{\mathrm d}$ a set ordinal.
For each $p\in\mathbb D$ there are $q\le p$ and a set sequence
$\langle d_i:i<\varepsilon_{\mathrm d}\rangle$ with $d_i\subseteq D_i$ predense
below $q$ for every $i$.
\end{lem}
\begin{proof}
Fix a completed initial segment $P$ containing $p$ with top $\lambda>\varepsilon_{\mathrm d}$.
The decreasing sequence starts at $p$ and maintains the
restriction $r=p\res P$ to $P$. At step $i$, let $u$ be the
current condition.
Put $E_i=\{v\res P:v\le u,\ v\in D_i\}\subseteq P\mathbin{\downarrow}r$.
Given $s\le_P r$, join $s$ with the tail of $u$ to obtain a condition
$w\le u$ with $w\res P=s$. Choose $v\le w$ in $D_i$. Then
$v\res P\in E_i$ and $v\res P\le_P s$, so $E_i$ is dense below $r$.
Take a maximal antichain $A$ in $E_i$. For each $t\in A$ choose
$v_t\in D_i$ with $v_t\le u$ and $v_t\res P=t$, and put
\[
 d_i=\{v_t:t\in A\}\subseteq D_i .
\]
Class replacement puts the chosen conditions in a common set-length initial segment.
Mix their tail names along $A$, using the top outside $r$. The resulting
$u'$ has restriction $r$, satisfies $u'\le u$, and has a tail forced
equal to that of $v_t$ by $t$ for each $t\in A$. If $w\le u'$, choose
$t\in A$ and $s\le_P w\res P,t$ by maximality of $A$ below $r$.
Joining $s$ with the tail of $w$ gives a condition below both
$w$ and $v_t$, in any initial segment containing $w$ and $v_t$. Thus $d_i$
is predense below $u'$.

At a limit stage $i\le\varepsilon_{\mathrm d}$, take the cut
$\sup_{\xi<i}(i_\xi+1)$, where $i_\xi$ contains $u_\xi$.
In its factorization over $P$, let $\dot{\mathbf u}$ name the sequence
of tails of $\langle u_\xi:\xi<i\rangle$. Then
\[
 r\Vdash |\operatorname{ran}(\dot{\mathbf u})|\le|\check i|
 \le|\check\varepsilon_{\mathrm d}|<\check\lambda .
\]
The tails are decreasing below $r$, so closure gives a name $\dot v$
with $r\Vdash\dot v\le\dot{\mathbf u}(\check\xi)$ for every $\xi<i$. Complete the
name by the top off $r$. Combining $r$ with the tail $\dot v$ gives
a condition extending all $u_\xi$. The final condition $q$ extends the condition
constructed at every step, so each $d_i$ is predense below $q$.

\end{proof}

Choose externally a filter $G$ meeting every dense class in
$\mathcal X$. For each initial segment $P$, the intersection $G_P=G\cap P$
is $P$-generic by completeness. Write $N[G]$ for the directed
union of the models $N[G_P]$, identifying names with their
translations. For an internal set name $\tau$, let $B_\tau$ be
the set in $N$ of conditions appearing in its transitive closure.
If $i(p)$ is a cut containing $p$, then Replacement gives a cut
$\sup_{p\in B_\tau}(i(p)+1)$ containing every condition in $B_\tau$.
Thus each such name has bounded support.

By completeness, the interpretation of a set name supported by $P$
agrees with its interpretation in $N[G_P]$. Thus the set part of the
class forcing extension is the directed union $N[G]$, and the inclusions
of the set extensions are end extensions.

By Lemma~\ref{preta}, $\mathbb D$ is pretame over $(N,\mathcal X)$.
The preservation theorem for pretame class forcing
\cite[Theorem~3.3]{antos-gitman} gives the axioms of $\ZFC$ other
than Power Set in the set part of the extension. We use the
axiom-by-axiom formulation for the countable model: internal set
names are interpreted using the generic quotient, as in the
set forcing extensions above.

For Power Set, take a completed initial segment $P$ containing a name $\dot x$
for $x$, with top $\lambda$ above $\xi=|\operatorname{dom}(\dot x)|^N$.
For $x\ne\varnothing$, enumerate the domain by
$\langle\dot y_i:i<\xi\rangle$ and choose $x_0\in x$ in $N[G_P]$.
Define $f:\xi\to x$ in $N[G_P]$ by
\[
 f(i)=
 \begin{cases}
 \dot y_i^{G_P},&\text{if some }(\dot y_i,p)\in\dot x\text{ has }p\in G_P,\\
 x_0,&\text{otherwise}.
 \end{cases}
\]
For each $y\in x$, some $(\dot y_i,p)\in\dot x$ with $p\in G_P$
has $y=\dot y_i^{G_P}=f(i)$, so $f\im\xi=x$. For any $y\subseteq x$
in a later stage extension, closure at $\xi<\lambda$ gives
\[
 f^{-1}[y]\in\pow(\xi)^{N[G_P]},\qquad
 y=f\im(f^{-1}[y])\in N[G_P].
\]
Thus $\pow(x)^{N[G_P]}=\pow(x)^{N[G]}$, with both sides equal to
$\{\varnothing\}$ for $x=\varnothing$.
Thus Power Set holds as well, and $N[G]\models\ZFC$.

Fix an infinite ordinal $\xi$ and choose a completed initial segment
with regular top $\lambda>\xi$. In the extension by the initial segment,
\[
 |\xi\times\xi|=|\xi|\cdot|\xi|=|\xi|,
 \qquad
 |\fin\xi\times\xi|=|\xi|^{<\omega}\cdot|\xi|=|\xi|<\lambda.
\]
Over the chosen extension $N[G_P]$, the quotients to later stages
are $<\lambda$-closed. Hence
\[
 \pow(\xi\times\xi)^{N[G]}=\pow(\xi\times\xi)^{N[G_P]},\qquad
 \pow([\xi]^{<\omega}\times\xi)^{N[G]}
 =\pow([\xi]^{<\omega}\times\xi)^{N[G_P]}.
\]
For $\eta\le\xi$, graphs of bijections and cofinal maps into $\eta$
from ordinals $\le\xi$ lie in $\pow(\xi\times\xi)$. Graphs of
colorings at $\eta$ into ordinals at most $\xi$ lie in
$\pow([\xi]^{<\omega}\times\xi)$. Thus the models agree on cardinals,
cofinalities and these colorings. For a singular $\eta>\kappa$,
choose such a initial segment with $\xi=\eta$. All colorings used to test
its earlier uniform bound occur there, and the witness sets
retain their sizes.

For a cardinal $\eta\ge\kappa$, take a completed initial segment $P$ with top
strictly above the successor of $\eta$ in its list. The preceding
argument at $\eta^+$ gives
\[
 \pow(\eta)^{N[G]}=\pow(\eta)^{N[G_P]},
 \qquad
 (\eta^+)^{N[G]}=(\eta^+)^{N[G_P]}.
\]
A bijection in $N[G_P]$ from its $\eta^+$ onto its power set of
$\eta$ is therefore a bijection in $N[G]$. Thus
$(2^\eta)^{N[G]}=(\eta^+)^{N[G]}$.

After the final collapse of $\mu$ over $N[G]$, the
argument of Section~\ref{limits} gives $\GCH$, the \J{} property at
every singular cardinal, and the two stated Rowbottom cardinals.
If the model has an inaccessible cardinal, pass to the rank below
its least inaccessible. In either case the final model has no
inaccessible cardinal. An uncountable regular limit cardinal
$\zeta$ there would satisfy
\[
 \cf(\zeta)=\zeta,\qquad 2^\eta=\eta^+<\zeta
 \quad\text{for every infinite cardinal }\eta<\zeta,
\]
so it would be inaccessible. The argument for successors and for
$\omega$ in Section~\ref{limits} now gives
Theorem~\ref{classmain}.

\section*{Acknowledgments}
I thank Renan Maneli Mezabarba and Vin\'icius de Oliveira Rodrigues
for their encouragement. I also thank Renan for the initial argument
at $\aleph_\omega$ that led to this work.
I received partial support
from the S\~ao Paulo Research Foundation (FAPESP) under grant
2025/09425-1.

\paragraph{Use of large language models.}
I used GPT-6.3 Astra to search the literature, develop and
check arguments, and draft and edit the manuscript.

\end{document}